\documentclass[11pt]{amsart}

\usepackage{amsmath,amssymb,latexsym,soul,cite,mathrsfs,amsfonts}
\usepackage{float}
\usepackage{xcolor}
\usepackage{color,enumitem,graphicx}
\usepackage{mathtools}
\usepackage[colorlinks=true,urlcolor=blue,
citecolor=blue,linkcolor=blue,linktocpage,pdfpagelabels,
bookmarksnumbered,bookmarksopen]{hyperref}
\usepackage[english]{babel}
\usepackage{outline}
\usepackage{comment}
\usepackage{frame}
\usepackage[left=1.9cm,right=1.9cm,top=2.0cm,bottom=2.0cm]{geometry}
\usepackage[hyperpageref]{backref}
\usepackage[colorinlistoftodos]{todonotes}
\makeatletter
\providecommand\@dotsep{5}
\def\listtodoname{List of Todos}
\def\listoftodos{\@starttoc{tdo}\listtodoname}
\makeatother
\usepackage{verbatim}
\numberwithin{equation}{section}
\newtheorem{thm}{Theorem}[section]
\newtheorem{prop}[thm]{Proposition}
\newtheorem{lem}[thm]{Lemma}

\newtheorem{definition}{Definition}

\newcommand{\R}{\mathbb{R}}
\newcommand{\D}{D_{\gamma}^{1,2}(\R^N)}

\newcommand{\2}{2^*_{\gamma, \mu}}
\newcommand{\dz}{\mathrm{d}z}
\newcommand{\dw}{\mathrm{d}w}

\title []{Critical Grushin-Choquard equation: existence, asymptotic behavior and nonlocal Br\'ezis-Nirenberg problem}
\author[Suman Kanungo]{Suman Kanungo}
\address[]{\newline\indent
	Department of Mathematics
	\newline\indent
	Indian Institute of Technology Bhilai
	\newline\indent
	491002, Durg, Chhattisgarh, India}
\email{\href{sumankau@iitbhilai.ac.in}{sumankau@iitbhilai.ac.in}}

\author[Pawan Kumar Mishra]{Pawan Kumar Mishra}
\address[]{\newline\indent
	Department of Mathematics
	\newline\indent
	Indian Institute of Technology Bhilai
	\newline\indent
	491002, Durg, Chhattisgarh, India}
\email{\href{pawan@iitbhilai.ac.in}{pawan@iitbhilai.ac.in}}
\begin{document}
	\begin{abstract}
		In this paper, we establish the existence of extremals for the best constant in a critical Hardy-Littlewood-Sobolev inequality associated with the Grushin operator. We further establish the sharp asymptotic behavior of positive weak solutions to the critical Grushin-Choquard equation. As an application, we investigate a class of nonlocal Br\'ezis-Nirenberg type problem involving the Grushin operator. We emphasize that the underlying problem lacks both the Riesz rearrangement inequality and translation invariance in the $x$-variables due to the degeneracy of the Grushin operator, thereby precluding a direct application of Lions' concentration-compactness principle. Furthermore, the nonlocal Choquard term breaks the invariance under the Grushin Kelvin transformation, which presents a significant obstacle to establishing the asymptotic behaviour of extremals. We have proved a version of Lions' concentration-compactness principle and developed an approach adapted from the study of critical quasilinear equations based on sub-super solutions to obtain the sharp asymptotic behavior of positive weak solutions.
	\end{abstract}
	\maketitle
	
\section{Introduction}
The Choquard equation
\begin{equation*}
	-\Delta u+Q(x)u
	=\left(\int_{\mathbb{R}^N}
	\frac{|u(y)|^p}{|x-y|^\mu} \mathrm{d}y\right)
	|u|^{p-2}u \quad\text{in }\mathbb{R}^N
\end{equation*}
has appeared in various models of mathematical physics. It originates from the study of polarons by Pekar \cite{Pekar} and was later introduced by Choquard in the modeling of a one-component plasma. Since then, considerable attention has been devoted to the existence and qualitative properties of solutions to the Choquard equation. 
For the case $N=3$, $\mu=1$, $p=2$, and $Q$ a positive constant, Lieb \cite{Lieb} proved the existence and uniqueness, up to translations, of a ground state by means of symmetric decreasing rearrangement inequalities. Lions \cite{Lions} obtained infinitely many radially symmetric solutions using variational methods. Further results concerning regularity, positivity, radial symmetry, and decay of ground states can be found in \cite{Cingolani, Ma, Moroz, Moroz2, Moroz3} and the references therein.

The critical case is closely related to the Hardy-Littlewood-Sobolev inequality. In this case, the corresponding sharp constant and its extremal functions play an important role in the study of critical Choquard problems. We recall the classical Hardy-Littlewood-Sobolev inequality  on $\R^N$ \cite{Hardy1, Hardy2, Hardy3, Sobolev}.
Let $1<r,s< \infty$ and $0<\mu<N$ satisfy $\frac{1}{r}+\frac{1}{s} + \frac{\mu}{N} = 2$, then
there exists a constant $C=C(N,\mu,r,s)>0$ such that
\begin{equation} \label{0.1}
	\left| \int_{\mathbb{R}^N}\int_{\mathbb{R}^N}
	\frac{f(x)g(y)}{|x-y|^\mu}\mathrm{d}x\mathrm{d}y \right|
	\leq C\|f\|_{L^r(\mathbb{R}^N)}
	\|g\|_{L^s(\mathbb{R}^N)},
\end{equation}
for all $f\in L^r(\mathbb{R}^N)$ and $g\in L^s(\mathbb{R}^N)$. Lieb \cite{Lieb1} proved the existence of extremals for \eqref{0.1} by applying the rearrangement inequalities and obtained their explicit form in the case $r=s=\frac{2N}{2N-\mu}.$ In particular, equality in \eqref{0.1} holds if and only if $f \equiv cg$ and $$f(x) = a\big( b^2 + |x-d|^2 \big)^{-\frac{2N-\mu}{2}},$$ for some $a \in \mathbb{C}$, $0 \neq b \in \R$ and $d\in \R^N$. 
For the critical Choquard equation, the relevant exponent is $p=2_\mu^*:=\frac{2N-\mu}{N-2},$ which is determined by the critical Sobolev embedding and the Hardy-Littlewood-Sobolev inequality. The corresponding sharp HLS inequality is closely related to the variational structure of the critical Choquard problem. In this direction, Gao and Yang \cite{Gao} studied the following nonlocal Br\'ezis-Nirenberg-type problem
\[
\left\{
\begin{aligned}
	-\Delta u &= \lambda u + \left( \int_\Omega \frac{ |u(y)|^{2^*_\mu}}{|x-y|^\mu} \mathrm{d}y\right) |u|^{2^*_\mu-2} u\quad &&\text{in } \Omega,\\[2mm]
	u &= 0 \quad &&\text{on } \partial\Omega,
\end{aligned}
\right.
\]
where $\Omega \subset \R^N$ is a smooth bounded domain and $\lambda>0$. They proved that, if $N\ge 4$, the problem admits a nontrivial solution for $\lambda>0$ provided $\lambda$ is not an eigenvalue of $-\Delta$ with Dirichlet boundary conditions. For $N=3$, they showed the existence of a threshold $\lambda_*>0$ such that the problem admits a nontrivial solution for $\lambda>\lambda_*$, again excluding the eigenvalues of $-\Delta$ with Dirichlet boundary conditions.

It is natural to ask whether analogous critical Choquard problems and Hardy-Littlewood-Sobolev inequalities can be formulated for degenerate operators with a non-Euclidean geometry. One such example is the Grushin operator. We first recall some basic facts about this operator. Tricomi \cite{Tricomi} introduced the degenerate differential operator $\frac{\partial^2}{\partial x^2}
+x\frac{\partial^2}{\partial y^2}$ in 1923. Later,
Grushin \cite{Grushin} and Baouendi \cite{Baouendi} independently generalized this class of degenerate operators, leading to what is now known as the Grushin operator. For $\gamma\geq 0$, the Grushin operator on $\mathbb{R}^N=\mathbb{R}^m\times\mathbb{R}^n$ is defined by
\[  \Delta_\gamma u(z) = \Delta_x u(z) + |x|^{2\gamma}\Delta_y u(z),\]
where $z=(x,y) \in \R^N$ with $x\in \R^m$, $y\in \R^n$, and $\Delta_x$, $\Delta_y$ denote the Laplace operator with respect to $x$ and $y$, respectively. This operator is elliptic for $x\neq 0$ and degenerates on the manifold $\{0\} \times \R^n$. When $\gamma$ is a nonnegative integer, this operator belongs to the class of H\"ormander-type operators \cite{Hormander}.
For non-integer $\gamma$, it can be viewed as a particular case of the more general class of operators 
$$\Delta_\alpha := \sum_{j=1}^N \frac{\partial}{\partial z_j} \left( \alpha_j^2 \frac{\partial}{\partial z_j} \right),$$ 
where $z = (z_1, \dots, z_N)$ and each $\alpha_j$ is a continuous function. This class of operators was studied in \cite{Franchi, Kogoj} using geometric techniques. The vector fields associated with $\Delta_\alpha$ are 
$X_j := \alpha_j \frac{\partial}{\partial z_j}$ for $j = 1, \dots, N$. 	In the Grushin case, these vector fields are given by
\[          
X_j = \frac{\partial}{\partial x_j} \text{ for } j = 1, \dots, m \quad \text{ and } 
X_{m+k} = |x|^\gamma \frac{\partial}{\partial y_k} \text{ for } k = 1, \dots, n, 
\]
and the corresponding Grushin gradient is denoted by 
$\nabla_\gamma := (X_1, \dots, X_N)$. The homogeneous norm associated with the Grushin operator is given by
$$
d(z) = \left(|x|^{2(\gamma+1)} +(\gamma+1)^2|y|^2
\right)^{\frac{1}{2(\gamma+1)}}, \quad \text{ for } z=(x,y) \in \R^m \times \R^n.
$$
The function $d(z)^{2-N_\gamma}$ is a constant multiple of the fundamental solution of $-\Delta_\gamma$ with pole at the origin (see \cite{Garofalo}). The anisotropic dilations naturally associated with the Grushin operator are defined as
\[
\delta_\tau(x, y) = \left( \tau x, \, \tau^{\gamma+1} y \right) \quad \text{for all} \ (x, y) \in \mathbb{R}^m \times \mathbb{R}^n, \ \tau > 0.
\]
It is well known that the operator $\Delta_\gamma$ is homogeneous of degree two with respect to these dilations, while the norm $d(z)$ is homogeneous and is of degree one.
The subadditivity of $t\mapsto t^{1/(\gamma+1)}$ and Minkowski's inequality give $d(z+w)\le d(z)+d(w)$ for all $z,w\in\R^N$.

Let $D_\gamma^{1,2}(\R^N)$ denotes the completion of $C_0^\infty(\R^N)$ with respect to the norm $\left( \int_{\R^N} |\nabla_\gamma u|^2\dz \right)^{1/2}.$ A fundamental inequality in the study of critical problems involving $\Delta_\gamma$ is the Sobolev inequality
\begin{equation} \label{0.2}
	\left(
	\int_{\mathbb{R}^N}|u|^{2_\gamma^*}\dz
	\right)^{\frac{2}{2_\gamma^*}} \leq C
	\int_{\mathbb{R}^N}|\nabla_\gamma u|^2\dz,
	\qquad
	\forall\; u\in C_0^\infty(\mathbb{R}^N),
\end{equation}
where $2_\gamma^*=\frac{2N_\gamma}{N_\gamma-2}$ is the critical Sobolev exponent associated with the homogeneous dimension $N_\gamma = m+(1+\gamma)n$. Throughout the paper we assume $\gamma>0$ and $m,n\ge1$, so that $N_\gamma>N$; for $\gamma=0$ the operator $\Delta_\gamma$ is the Laplacian and our results are covered by \cite{Gao, Lieb1, Lions3}. The inequality \eqref{0.2} follows from the Poincar\'e inequality established in \cite{Franchi1} (see also \cite{Loiudice1}). The existence of extremal functions for \eqref{0.2} was studied by Monti \cite{Monti1} for $m=1$, $n\in\mathbb{N}$, and $\gamma>1$ using a rearrangement argument. In the case $m=n=\gamma=1$, Beckner \cite{Beckner} obtained an explicit extremal function, given by
$[(1+x^2)^2+y^2]^{-1/4}$.
Monti and Morbidelli \cite{Monti2} considered the critical equation
\begin{equation}\label{0.3}
	-\Delta_\gamma u=u^{2_\gamma^*-1} \qquad\text{in }\R^N,
\end{equation}
and established the uniqueness and symmetry properties of positive solutions. They also observed that the existence of solutions to \eqref{0.3} can be addressed by Lions' concentration-compactness argument. Alves et al. \cite{Alves} further studied the attainment of the optimal constant 
\begin{equation*}
	S_\gamma :=
	\inf_{\substack{u\in D_\gamma^{1,2}(\R^N)\
			\|u\|_{L^{2_\gamma^*}(\R^N)}=1}}
	\|\nabla_\gamma u\|_{L^2(\R^N)}^2,
\end{equation*}
in the Sobolev inequality \eqref{0.2}.
Loiudice \cite{Loiudice} analyzed the asymptotic behavior of positive solutions to \eqref{0.3}. In particular, any positive extremal function $u$ associated with $S_\gamma$ satisfies
$$
C_1d(z)^{2-N_\gamma} \leq u(z) \leq C_2 d(z)^{2-N_\gamma},
\qquad d(z)\geq R,
$$
for some positive constants $C_1$, $C_2$, and $R$. In the light of above asymptotic behaviour of extremals, 
Alves et al. \cite{Alves} extended the pioneering work of Br\'ezis and Nirenberg \cite{Brezis} to the Grushin setting by studying the critical problem
\begin{equation*}
	\left\{ \begin{aligned} 
		&-\Delta_\gamma u = \lambda u + |u|^{2^*_\gamma-2} u \quad &&\text{ in } \Omega,\\
		& u = 0 \quad &&\text{ on } \partial\Omega,
	\end{aligned} \right.
\end{equation*}
where $\Omega\subset\R^N$, $N\geq3$, is a bounded domain with smooth boundary, $\Omega \cap \{x=0\} \neq \emptyset$ and $\lambda>0$. Several related problems involving the Grushin operator have been investigated in recent years, see \cite{Abatangelo, Alves1, Bahrouni1, Bahrouni2, Bahrouni3, Bal1, Bal2, Baldelli, Ambrosio, Gandal1, Molica} and the references therein.

In contrast to the local critical problems discussed above, relatively few works have addressed Choquard-type problems involving the Grushin operator; see, for example, \cite{Bernini, Kanungo, Rahal, Wei}. The study of such problems is closely connected with a Hardy-Littlewood-Sobolev inequality adapted to the Grushin geometry. We recall the following result, see \cite{Kanungo} for a proof.
\begin{prop}[Grushin HLS inequality] 
	\label{Hardy}
	Let $s, r > 1$ and $0 < \mu < N_\gamma$ with $\frac{1}{s} + \frac{\mu}{N_\gamma} + \frac{1}{r} = 2$. Let $f \in L^{s}(\R^N)$ and $h \in L^{r}(\R^N)$. There exists a positive constant $C_{s,N_\gamma, \mu, r}$, independent of $f, h$ such that
	\begin{equation*} 
		\int_{\R^N} \int_{\R^N} \frac{f(z)h(w)}{d(z-w)^{\mu}}\dz \dw \leq C_{s,N_\gamma, \mu, r}\|f\|_{L^s(\R^N)}\|h\|_{L^r(\R^N)}. 
	\end{equation*}
\end{prop}
Taking $f = h = |u|^{t}$ and $s=r = \frac{2N_\gamma}{2N_\gamma-\mu}$ and using Sobolev embedding $\D \hookrightarrow L^{2^*_\gamma}(\R^N)$, we can deduce that the term
\begin{align}
	\int_{\R^N} \int_{\R^N} \frac{|u(z)|^{t} |u(w)|^{t}}{d(z-w)^\mu}\dz  \dw  \nonumber
\end{align}
is well defined when
\[     \frac{2N_\gamma t}{2N_\gamma-\mu} = \frac{2N_\gamma}{N_\gamma-2}    \quad \text{ which gives } \quad t = \frac{2N_\gamma-\mu}{N_\gamma-2}. \] 
Thus, we define the critical exponent $\2 = \frac{2N_\gamma-\mu}{N_\gamma-2}$. The above discussion leads naturally to the study of nonlocal critical problems involving the Grushin operator. In this paper, we consider the critical Grushin-Choquard equation
\begin{equation}
	\label{1.1}
	\left\{
	\begin{aligned}
		& -\Delta_{\gamma} u = \left( \int_{\R^N} \frac{ |u(w)|^{\2}}{d(z-w)^\mu} \ \mathrm{d}w\right) |u|^{\2-2} u\quad &&\text{in } \R^N,\\
		&u \in D^{1,2}_\gamma(\R^N).
	\end{aligned}
	\right.
\end{equation}
We recall the notion of a weak solution to \eqref{1.1}.
\begin{definition}
	A function $u\in \D$ is called a weak solution of the  equation \eqref{1.1} if
	\[
	\int_{\mathbb R^N}
	\nabla_\gamma u \cdot \nabla_\gamma \varphi \dz=
	\int_{\mathbb R^N} \left( \int_{\R^N} \frac{ |u(w)|^{\2}}{d(z-w)^\mu} \ \mathrm{d}w\right) |u(z)|^{\2-2}u(z)\varphi\dz
	\]
	for every $\varphi\in C_0^\infty(\mathbb R^N)$.
\end{definition}
Our first objective is to establish the existence of nontrivial solutions to \eqref{1.1}. 
By Proposition \ref{Hardy} and the Sobolev embedding, we obtain
\begin{align*}
	\int_{\R^N} \int_{\R^N} \frac{ |u(z)|^{\2} |u(w)|^{\2}}{d(z-w)^\mu} \dz \dw   \leq  C_{N_\gamma,\mu} \|u\|_{L^{2^*_\gamma}(\R^N)}^{2\2}.
\end{align*}
Thus,
\begin{equation}\label{hls}
	S_{H,L,\gamma}\left( \int_{\R^N} \int_{\R^N} \frac{ |u(z)|^{\2} |u(w)|^{\2}}{d(z-w)^\mu} \dz \dw \right)^{\frac{1}{\2}} \le \int_{\R^N} |\nabla_\gamma u|^2 \dz, 
\end{equation}
where $S_{H,L,\gamma}$ is the best constant for the inequality \eqref{hls}, which can be characterized by the following minimization problem 
\begin{equation}
	\label{1.12}
	S_{H,L,\gamma} : = \inf\left\{ \|\nabla_\gamma u\|_{L^2(\R^N)}^2: u\in D^{1,2}_\gamma(\R^N), \int_{\R^N} \int_{\R^N} \frac{ |u(z)|^{\2} |u(w)|^{\2}}{d(z-w)^\mu} \dz \dw = 1 \right\}.
\end{equation}
The attainability of $S_{H,L,\gamma}$ is closely related to the existence of nontrivial solutions to \eqref{1.1}. Indeed, after a suitable normalization, any minimizer of \eqref{1.12} gives rise to a nontrivial solution of \eqref{1.1}.

In the Euclidean setting, extremals for the Hardy-Littlewood-Sobolev inequality can be obtained using symmetric decreasing rearrangement \cite{Lieb1}. However, in the Grushin setting, the corresponding rearrangement argument is not directly applicable. We therefore establish the attainability of $S_{H, L,\gamma}$ by a concentration-compactness argument. While the concentration-compactness method of Lions \cite{Lions1} is a standard tool for proving the existence of extremals for critical Sobolev inequalities in the Euclidean setting, its direct application to the Grushin HLS inequality is more delicate due to the loss of translation invariance in the $x$-variables. To overcome this difficulty, we combine concentration-compactness with the dilation invariance of the problem and translation invariance in the $y$-variables to establish the attainability of $S_{H,L,\gamma}$. We state our first main theorem in this regard as follows. 

\begin{thm}
	\label{thm1}
	There exists some nonnegative function $u$ satisfying $\int_{\R^N} \int_{\R^N} \frac{ |u(z)|^{\2} |u(w)|^{\2}}{d(z-w)^\mu} \dz \dw =1$ and $\|\nabla_\gamma u\|_{L^2(\R^N)}^2 = S_{H,L,\gamma}$.
\end{thm}

Our second main result concerns the qualitative properties of positive weak solutions to the critical Grushin-Choquard equation \eqref{1.1}. Having established the existence of nontrivial solutions, we next investigate their asymptotic behavior at infinity. Decay estimates for critical Grushin equations have been studied previously. Loiudice \cite{Loiudice} studied the asymptotic behavior of positive solutions to the critical Grushin equation \eqref{0.3}
using the Grushin Kelvin transform introduced by Monti and Morbidelli \cite{Monti2}. 
The exact decay rate for solutions of an analogous Grushin equation involving a Hardy-type term was obtained in \cite{Loiudice2}, again using the Kelvin transform. For the critical Grushin-Choquard equation \eqref{1.1}, however, the Grushin Kelvin transform cannot be used since the equation is not invariant under this transformation, in contrast with the Euclidean critical Choquard equation, which is invariant under the classical Kelvin transform. We therefore develop an approach adapted from the study of the quasilinear equations to establish the asymptotic behavior of positive solutions.

In the Euclidean setting, Egnell \cite{Engell} first addressed the problem of determining the sharp decay rate of weak solutions to equations with critical growth by pointing out that, in contrast to the semilinear case, the absence of the Kelvin transform in the quasilinear setting makes the analysis more difficult and proposed a direct approach for the $p$-Laplacian. Vassilev \cite{Vassilev} later obtained almost-sharp decay estimates for critical singular equations, while V\'etois \cite{Vetois} established the exact decay rate using refined regularity estimates. More recently, Gandal, Loiudice, and Tyagi \cite{Gandal} studied the critical equation involving the Grushin $p$-Laplace operator and obtained the exact decay rate by adapting the approach of V\'etois \cite{Vetois}. In the present nonlocal Grushin-Choquard setting, however, the approach of \cite{Vetois} cannot be applied directly because of the nonlocal term, which creates additional difficulties, particularly in obtaining the required upper decay estimate. We therefore develop a different approach inspired by Xiang \cite{Xiang} to establish the exact decay rate of positive weak solutions to \eqref{1.1}.

Xiang \cite{Xiang} studied the asymptotic behavior of solutions to quasilinear equations with a Hardy-type term by means of a comparison principle, while Dai et al. \cite{Dai} considered quasilinear Choquard equations. These approaches motivate the use of comparison arguments in our setting. However, the presence of the Grushin operator introduces an additional difficulty. Since it is not invariant under the action of $O(N)$, standard radial functions expressed as powers of the homogeneous distance $d(\cdot)$ are not suitable global comparison functions, particularly near the degenerate set $\{x=0\}$. To overcome this difficulty, we construct global barrier functions adapted to the Grushin geometry and apply a comparison principle to obtain the required upper-decay estimate.

If $0<\mu\le 4$, then for any $u \in D^{1,2}_\gamma(\R^N)$ the function
$V(z):= \left( \int_{\R^N} \frac{|u(w)|^{\2}}{d(z-w)^\mu} \dw \right) |u(z)|^{\2-2} $ belongs to $L^{N_\gamma/2}(\R^N)$
and hence it is finite and well-defined almost everywhere. Indeed by the Grushin HLS inequality \cite[Theorem 3]{Kanungo} and H\"older's inequality, we have
\begin{align*}
	\|V\|_{L^{\frac{N_\gamma}{2}}(\R^N)} \leq \left\|\int_{\R^N} \frac{|u(w)|^{\2}}{d(z-w)^\mu} \dw\right\|_{L^{\frac{2N_\gamma}{\mu}}(\R^N)} \|u\|_{L^{2^*_\gamma}(\R^N)}^{\frac{4-\mu}{N_\gamma-2}} \leq C_{N_\gamma,\mu} \|u\|_{L^{2^*_\gamma}(\R^N)}^{2\2-2}.
\end{align*}
This observation allows us to view \eqref{1.1} as a generalized equation of the form
\begin{equation}\label{1.2}
	-\Delta_\gamma u=V(z)u
	\qquad\text{in }\mathbb R^N,
\end{equation}
with $0\leq V\in L^{N_\gamma/2}(\mathbb R^N)$. We first establish the boundedness and regularity properties of nonnegative weak solutions to this generalized equation \eqref{1.2}. By adapting the De Giorgi-Moser iteration scheme to the Grushin setting, we obtain local integrability and boundedness estimates that provide the starting point for studying the behavior of solutions at infinity. The iteration argument first yields $u\in L^r_{\mathrm{loc}}(\mathbb R^N)$ for every $0<r<\infty.$ Moreover, there exist $\overline \sigma>0$ and $\widehat r\geq 2_\gamma^*$ such that, for every $\overline r\geq\widehat r$,
$$
\|u\|_{L^{\overline r}(B_d^c(0,2R))}
\leq
\frac{C}{R^{\frac{N_\gamma-2}{2}+\overline{\sigma}}}
$$
for all sufficiently large $R$, where $C$ is independent of $\overline r$ and $R$. If, in addition, $V\in L^q_{\mathrm{loc}}(\mathbb R^N),$ for some $q>\frac{N_\gamma}{2},$ then the same regularity argument gives
$u\in L^\infty_{\mathrm{loc}}(\mathbb R^N).$
To obtain a global pointwise estimate, we assume that the local $L^q$-norms of $V$ are uniformly bounded outside a sufficiently large ball. Combining this condition with the preceding $L^{\overline r}$-estimates yields, for some $\overline \sigma>0$,
$$
u(z)\leq
\frac{C}{1+d(z)^{\frac{N_\gamma-2}{2}+\overline \sigma}}
\qquad\text{in }\mathbb R^N.
$$
In particular, $u\in L^\infty(\mathbb R^N)$. Finally, if $V$ satisfies the additional decay condition $V(z)\leq Cd(z)^{-\beta},$ with $\beta>2,$
for sufficiently large $d(z)$, then the improved decay can be combined with preceding regularity and comparison arguments to obtain the sharp two-sided estimate
$$
\frac{c_0}{1+d(z)^{N_\gamma-2}} \leq u(z)\leq
\frac{C_0}{1+d(z)^{N_\gamma-2}}, \qquad \text{ in } \R^N,
$$
for some $c_0, C_0 >0$.

Finally, we verify that the Choquard potential $V$ satisfies all the assumptions discussed above, which leads to the sharp asymptotic behavior of positive weak solutions of \eqref{1.1}. Our second main result can therefore be stated as follows.

\begin{thm}
	\label{thm1.2}
	Let $0<\mu<N_\gamma$ with $\mu\le 4$, and let $u$ be any positive weak solution of \eqref{1.1}. Then there exist positive constants $c_0$ and $C_0$ such that
	\[
	\frac{c_0}{1+d(z)^{N_\gamma-2}}\le u(z)\le
	\frac{C_0}{1+d(z)^{N_\gamma-2}} \quad \text{ in } \R^N.
	\]
\end{thm}

The asymptotic behavior established in Theorem \ref{thm1.2} is then used to investigate a class of nonlocal  Br\'ezis-Nirenberg type problems involving the Grushin operator. Specifically, we consider
\begin{equation} \label{1}
	\left\{
	\begin{aligned}
		-\Delta_{\gamma} u &= \lambda u + \left( \int_\Omega \frac{ |u(w)|^{\2}}{d(z-w)^\mu} \,\mathrm{d}w\right) |u|^{\2-2} u\quad &&\text{in } \Omega,\\[2mm]
		u &= 0 \quad &&\text{on } \partial\Omega,
	\end{aligned}
	\right.
\end{equation}
where  $\Omega \subset \mathbb{R}^N$, $N\geq 3$, is a bounded domain with smooth boundary satisfying $\Omega\cap\{x=0\}\neq\emptyset,$ $\lambda>0$ is a real parameter, and $0<\mu < N_\gamma$. 

For a bounded set $\Omega \subset \R^N$, let $H^1_{0,\gamma}(\Omega)$ denote the completion of $C_0^\infty(\Omega)$ with respect to the norm $ \left( \int_{\Omega} |\nabla_\gamma u|^2 dz\right)^{1/2}$. 
For every bounded domain $\Omega$, the space $H^1_{0,\gamma}(\Omega)$ is continuously embedded into $L^p(\Omega)$ for $p \in [1,2_\gamma^*]$
and the embedding is compact for $p \in [1,2_\gamma^*),$
see \cite{Holanda,Kogoj, Loiudice1}. Let $\lambda_1(\Omega) $ denote the first eigenvalue of the operator $-\Delta_\gamma$ with Dirichlet boundary condition. The characterization of $\lambda_1$ is given by
\begin{equation*}
	\lambda_1 = \min_{u\in H^1_{0,\gamma}(\Omega)\setminus \{0\}} \frac{\int_\Omega|\nabla_\gamma u |^2 \dz}{\int_\Omega |u|^2 \dz }.
\end{equation*}
Unlike the Euclidean setting considered in \cite{Gao}, explicit extremals for the Hardy-Littlewood-Sobolev inequality are not available in the Grushin setting. However, Theorem \ref{thm1.2} provides the precise asymptotic behavior of positive extremals. This allows us to perform the Br\'ezis-Nirenberg expansions using a family of concentrating extremals. The argument relies only on qualitative properties of these extremals, in particular their decay at infinity established in Theorem \ref{thm1.2}.
Motivated by the Br\'ezis-Nirenberg problems \cite{Alves, Brezis, Gao}, we then establish existence results for \eqref{1}.
\begin{thm}{\label{thm1.3}}
	Assume $\Omega$ is a bounded domain of $\R^N$ with smooth boundary, $\Omega\cap \{ x=0\}\neq\emptyset$ and $\mu \in (0,N_\gamma)$. Then the following results hold
	\begin{itemize}
		\item[(i)] If $N_\gamma\ge 4$ and $\mu\le 4$, then \eqref{1} has a nontrivial solution for every $\lambda \in (0,\lambda_1)$.
		\item[(ii)] If $N_\gamma <4$, then there exists $\overline{\lambda}>0$ such that \eqref{1} has a nontrivial solution for every $\lambda \in (\overline{\lambda}, \lambda_1).$
	\end{itemize}
\end{thm}
Throughout this paper, $ B_d(0,r)$ denotes the ball of radius $r>0$, centered at the origin with respect to the homogeneous norm $d(z)$, i.e.,
\[
B_d(0,r) = \left\{ z \in \mathbb{R}^N \, : \, d(z) < r \right\}.
\]
The paper is organized as follows. In Section \ref{sec2}, we prove an analogue of the concentration-compactness principle used in the sequel. We also prove the existence of extremals for the critical Grushin-Hardy-Littlewood-Sobolev inequality \eqref{hls}. In Section \ref{sec3}, we study the asymptotic behavior of positive weak solutions to the critical Grushin-Choquard equation \eqref{1.1}. We first establish the required regularity and integrability estimates and then derive the precise decay rate at infinity.
In Section \ref{sec4}, we apply the asymptotic properties of the extremals to the nonlocal Br\'ezis-Nirenberg problem \eqref{1}. We construct suitable concentrating functions from the extremals and obtain the necessary asymptotic expansions. These estimates are then used to establish the existence of nontrivial solutions under the conditions stated in Theorem \ref{thm1.3}.

\section{Existence of minimizers}
\label{sec2}
In this section, we prove Theorem \ref{thm1} by establishing the attainability of the optimal constant $S_{H,L,\gamma}$ in \eqref{1.12}. Our approach is based on the concentration-compactness principle of Lions \cite{Lions1, Lions2, Lions3, Lions4}. These methods have also been adapted to nonlocal problems; see \cite{Gao1} for a nonlocal version of Lions' second concentration-compactness principle. However, unlike the Euclidean setting, the Grushin framework presents several additional difficulties. In particular, the Grushin gradient is not invariant under translations because of the weight $|x|^\gamma$. A related lack of translation invariance occurs in Stein-Weiss inequalities on the Heisenberg group \cite{Chen}. Moreover, the critical Choquard nonlinearity involves a nonlocal convolution term whose compactness properties require a separate analysis.  

To overcome these difficulties, we first establish an analogue of Lions' first concentration-compactness principle in the present setting and then apply it to analyze minimizing sequences for \eqref{1.12}. Similar concentration-compactness arguments have been used to study extremals for the Hardy-Littlewood-Sobolev inequality on the Heisenberg group, see Han \cite{XHan}. Since, to the best of our knowledge, an analogous result has not been established in the Grushin setting, we include its proof for completeness.

\begin{lem}
	\label{lem2.1} Let $\{\rho_i\}$ be a nonnegative sequence in $L^1(\R^N)$ satisfying $\int_{\R^N} \rho_i(z) \dz = L$, where $L>0$ is fixed. Then up to a subsequence, one of the following alternatives holds:\\
	\textbf{(i) Vanishing.} For every $R > 0$, we have
	\[
	\lim_{i \to \infty} \sup_{\omega \in \R^N} \int_{B_d(\omega, R)} \rho_i \dz = 0.
	\]
	\textbf{(ii) Concentration.} There exists a sequence $\{\omega_i\}$ in $\R^N$ such that for every $\varepsilon > 0$, there exists $R_\varepsilon > 0$ satisfying
	\[
	\int_{B_d(\omega_i,R_\varepsilon)} \rho_i \dz \ge L - \varepsilon
	\quad \text{for all } i \in \mathbb{N}.
	\]
	\textbf{(iii) Dichotomy.} There exists $0 < \kappa < L$ such that for every $\varepsilon > 0$, there exist $R_0 > 0$, $i_\varepsilon\in\mathbb N$, a sequence $\{\omega_i\} \subset \R^N$ and a sequence $R_i\to\infty$ such that the nonnegative functions $\rho_i^1:=\rho_i\chi_{B_d(\omega_i,R_0)}$ and $\rho_i^2:=\rho_i\chi_{B_d^c(\omega_i,R_i)}$ satisfy, for all $i\ge i_\varepsilon$,
	\begin{enumerate}
		\item $0 \le \rho_i^1 + \rho_i^2 \le \rho_i$,
		\item $\text{distance}(\operatorname{supp}(\rho_i^1),  \operatorname{supp}(\rho_i^2)) \to \infty$ as $i \to \infty$,
		\item
		\[
		\int_{\R^N} \left| \rho_i-(\rho_i^1+\rho_i^2)\right| \dz \le \varepsilon, \quad \left| \kappa - \int_{\R^N} \rho_i^1 \dz\right| \le \varepsilon,\quad \left| (L - \kappa) - \int_{\R^N} \rho_i^2 \dz\right| \le \varepsilon.
		\]
	\end{enumerate}
\end{lem}
\begin{proof}
	Define the L\'evy concentration functions
	\[
	Q_i(R) := \sup_{\omega \in \R^N} \int_{B_d(\omega, R)} \rho_i \dz,
	\quad R \ge 0.
	\]
	Then each $Q_i$ is nonnegative, nondecreasing, and satisfies
	$Q_i(0) = 0, Q_i(\infty) = L.$
	Moreover, $Q_i \in BV([0,\infty))$. Then there exists a subsequence (still denoted by $Q_i$) and a nondecreasing function $Q \in BV([0,\infty))$ such that
	$Q_i(R) \to Q(R)$ for all $R \ge 0.$
	Set
	\[
	\kappa := \lim_{R \to \infty} Q(R), \quad 0 \le \kappa \le L.
	\]
	\textbf{Case (i): $\kappa = 0$.}
	For any $R > 0$, we have $Q(R) = 0$, hence
	$\lim_{i \to \infty} Q_i(R) = 0,$
	which implies
	\[
	\lim_{i \to \infty} \sup_{\omega \in \R^N} \int_{B_d(\omega,R)} \rho_i \dz= 0.
	\]
	\textbf{Case (ii): $\kappa = L$.}
	Fix $\varepsilon>0$. Choose $R_1, R_2 > 0$ such that
	\[
	Q(R_1) > \frac{L}{2}, \qquad Q(R_2) > L - \frac{\varepsilon}{2}.
	\]
	Since $Q_i(R_j)\to Q(R_j)$ for $j=1,2$, there exists
	$i_\varepsilon \in\mathbb N$ such that for all $i\ge i_\varepsilon$,
	\[
	Q_i(R_1)>\frac{L}{2},
	\qquad
	Q_i(R_2)>L-\frac{\varepsilon}{2}.
	\]
	By the definition of $Q_i$, there exist sequences $\{\omega_i^1\}, \{\omega_i^2\} \subset \R^N$ such that
	\[
	\int_{B_d(\omega_i^1 ,R_1)} \rho_i \ge Q_i(R_1) - \frac{1}{i}, \quad
	\int_{B_d(\omega_i^2,R_2)} \rho_i \ge Q_i(R_2) - \frac{1}{i}.
	\]
	Hence, for all $i \ge i_\varepsilon$,
	\[
	\int_{B_d(\omega_i^1,R_1)} \rho_i \dz+ \int_{B_d(\omega_i^2,R_2)} \rho_i \dz > L,
	\]
	which implies that the two balls intersect and we obtain
	$B_d(\omega_i^2,R_2) \subset B_d(\omega_i^1, R_1 + 2R_2).$
	Therefore,
	\[
	\int_{B_d(\omega_i^1, R_1 + 2R_2)} \rho_i \dz \ge Q_i(R_2) - \frac{1}{i} \ge L-\varepsilon, \quad \text{for all } i \ge i_\varepsilon,\ i\ge 2/\varepsilon.
	\]
	For the finitely many $i < i_\varepsilon$, choose $R_0>0$ such that
	\[
	\int_{B_d(0,R_0)} \rho_i \dz  \ge L - \varepsilon, \quad \text{ for all } i< \max\{i_\varepsilon,2/\varepsilon\}.
	\]
	Finally, let $R_\varepsilon = \max\{ R_0, R_1+2R_2\}$ and define $\omega_i = 0$ for $i<\max\{i_\varepsilon,2/\varepsilon\}$ and $\omega_i = \omega_i^1$ otherwise. Thus, case (ii) is proved.\\
	\textbf{Case (iii): $0 < \kappa < L$.}
	Fix $\varepsilon > 0$. Choose $R_0 > 0$ such that
	\[
	Q(R_0) > \kappa - \frac{\varepsilon}{8}.
	\]
	Then there exists $i_\varepsilon\in\mathbb N$ such that for all $i\ge i_\varepsilon$, we have
	\[
	\kappa - \frac{\varepsilon}{4} < Q_i(R_0) < \kappa + \frac{\varepsilon}{4}.
	\]
	By the definition of $Q_i$, there exists $\{\omega_i\} \subset \R^N$ satisfying
	\[
	\int_{B_d(\omega_i,R_0)} \rho_i \dz > \kappa - \frac{\varepsilon}{2}.
	\]
	For sufficiently large $i_\varepsilon$, we can find a sequence $\{R_i\}$ with $R_i \to \infty$ such that 
	\[
	\int_{B_d(\omega_i,R_i)} \rho_i \dz < \kappa + \frac{\varepsilon}{2}, \quad \text{ for all } i \ge i_\varepsilon.
	\]
	Now, we may assume $R_0 < R_i$, it follows that
	\[  \kappa - \frac{\varepsilon}{2} \le \int_{B_d(\omega_i,R_0)} \rho_i \dz \leq \int_{B_d(\omega_i,R_i)} \rho_i \dz \leq \kappa+ \frac{\varepsilon}{2}. \]
	Finally, define $\rho_i^1 := \rho_i \chi_{B_d(\omega_i,R_0)},$ and $\rho_i^2 := \rho_i \chi_{B_d^c(\omega_i,R_i)}.$
	Then $0 \leq \rho_i^1 + \rho_i^2 \leq \rho_i,$
	and
	\[   \int_{\R^N} (\rho_i- \rho_i^1 -\rho_i^2) \dz = \int_{R_0 \leq d(z-\omega_i) \leq R_i} \rho_i \dz \le (\kappa +\frac{\varepsilon}{2}) - (\kappa-\frac{\varepsilon}{2})  \le \varepsilon.\]
	This concludes the proof.
\end{proof}
Let $\{\tilde{u}_i\}_{i\in \mathbb{N}}$ be a minimizing sequence for problem \eqref{1.12}, that is,
\[
\int_{\R^N} \int_{\R^N} \frac{ |\tilde u_i(z)|^{\2} |\tilde u_i(w)|^{\2}}{d(z-w)^\mu} \dz \dw = 1, \ \forall \ i\in \mathbb{N} \quad \text{and} \quad \lim_{i\to\infty}
\|\nabla_\gamma \tilde{u}_i \|_{L^2(\R^N)}^2
= S_{H,L,\gamma}.
\]
Define the nonnegative functions
\begin{equation*}
	\tilde\rho_i(z) := |\nabla_\gamma \tilde u_i(z) |^2 + \left( \int_{\R^N} \frac{ |\tilde u_i(w)|^{\2}}{d(z-w)^\mu}\dw\right) |\tilde u_i(z)|^{\2},
\end{equation*}
and let $$L_i:= \int_{\R^N} \tilde\rho_i(z) \dz.$$ 
Since $\{\tilde u_i\}$ is a minimizing sequence for \eqref{1.12}, then it follows that
\[L_i =  \int_{\R^N} |\nabla_\gamma \tilde u_i |^2 \dz + \int_{\R^N} \left( \int_{\R^N} \frac{ |\tilde u_i(w)|^{\2}}{d(z-w)^\mu}\dw\right) |\tilde u_i(z)|^{\2} \dz \geq S_{H,L,\gamma} + 1,
\]
and $L_i$ being bounded, passing to a subsequence if necessary, we may assume that $L_i \to L:= S_{H,L,\gamma} + 1$. Hence, Lemma \ref{lem2.1} applies to the sequence
$\{\tilde{\rho}_i\}$. Therefore, one of the three alternatives holds. 

We first show that vanishing will not occur. Define
\[   \tilde{Q}_i(R):= \sup_{\tilde y \in \R^n} \int_{B_d((0,\tilde y), R)} \tilde \rho_i(z) \dz.   \]
Note that Lemma \ref{lem2.1} remains valid, with the same proof, if $Q_i$ is replaced by $\tilde Q_i(R)$. Since all centres in the proof are chosen as centres of balls almost attaining $\tilde Q_i(R)$, the points $\omega_i$ in (ii) and (iii) are then of the form $(0,y_i)$, $y_i\in\R^n$. We apply Lemma \ref{lem2.1} in this form.
Since $\tilde{Q}_i$ is a nondecreasing continuous function and
$\tilde{Q}_i(0)= 0,$ $\lim_{R \to \infty} \tilde Q_i(R) = L_i > 1,$ there exists $\sigma_i >0$ such that $$\tilde{Q}_i(\sigma_i)= \frac{1}{2}.$$
Now, we define the rescaled sequence $\{u_i\}_i$ by
\[
u_i(z) :=
\sigma_i^{\frac{N_\gamma- 2}{2}}
\tilde u_i(\sigma_i x, \sigma_i^{\gamma+1} y ), 
\qquad \text{ for all } i \in \mathbb{N} \ \text{ and }
z=(x,y)\in \R^m \times \R^n.
\]
It is straightforward to verify that $\{u_i\}_i$ is still a minimizing sequence for \eqref{1.12}. Set
\begin{equation*}
	\rho_i(z) := |\nabla_\gamma u_i(z) |^2 + \left( \int_{\R^N} \frac{ |u_i(w)|^{\2}}{d(z-w)^\mu}\dw\right) |u_i(z)|^{\2}.
\end{equation*}
A direct computation yields
\begin{align}
	\tilde{Q}_i(\sigma_i) = \sup_{\tilde y \in \R^n} \int_{B_d((0,\tilde y), 1)} \rho_i(z) \dz = \frac{1}{2}. \label{2.0}
\end{align}
Since problem \eqref{1.12} is invariant under translations in $y$-variable, the translated sequence
\begin{equation} \label{sequence}  \widehat{u}_i(x,y) : = u_i(x,y+\tilde{y}_i ), \quad \text{ for all } (x,y) \in \R^m \times \R^n \text{ and } \tilde y_i\in\mathbb R^n,
\end{equation}
is again a minimizing sequence. Choosing $\tilde{y}_i \in \R^n$  so that
\begin{equation}
	\int_{B_d((0,\tilde{y}_i),1)} \rho_i(z) \dz = \sup_{\tilde y \in \R^n} \int_{B_d((0,\tilde y), 1)} \rho_i(z) \dz = \frac{1}{2}. \nonumber
\end{equation}
and relabeling the new sequence $\{\widehat u_i\}$ as $\{u_i\}$, we may assume that
\begin{equation} \nonumber
	\int_{B_d(0,1)} \rho_i(z) \dz =\frac{1}{2}.
\end{equation} 
Hence,  it rules out the vanishing case (i) in the concentration-compactness principle.

Next, we will show that the dichotomy case (iii) cannot occur. Consequently, only the concentration case (ii) remains, which will be the focus of our analysis.
\begin{lem} \label{lem2.2}
	For the minimizing sequence $\{u_i\}$ constructed above, the dichotomy case {\rm (iii)} in the concentration-compactness principle cannot occur.
\end{lem}
\begin{proof}
 Assume, by contradiction, that the dichotomy case {\rm (iii)} occurs.  Since $\{u_i\}$ is a minimizing sequence, it follows that $L_i\longrightarrow L=S_{H,L,\gamma}+1.$ By the dichotomy assumption, there exists $\kappa\in(0,L)$ such that for every $\varepsilon>0$, there exist $\omega_i=(0,y_i)$, $R_0, R_i >0$ with $R_i>R_0$ and $R_i \to \infty$ satisfying
 \begin{equation}\label{2.1}
 	\left| \kappa -\int_{B_d(\omega_i,R_0)} \rho_i(z)\dz
 	\right| <\varepsilon,
 	\quad \text{and} \quad
 	\int_{B_d(\omega_i,R_i)\setminus B_d(\omega_i,R_0)}
 	\rho_i(z)\dz
 	<\varepsilon.
 \end{equation}
 Let $\xi,\eta\in C^\infty(\R^N)$ satisfy $0\le \xi,\eta\le1,$
 $\xi(z)=1 \text{ if } d(z)\le1,$
 $\xi(z)=0 \text{ if } d(z)\ge2,$
 and $\eta(z)=0 \text{ if } d(z)\le\frac12,
 \eta(z)=1 \text{ if } d(z)\ge1.$
 Define
 \[
 \xi_i(z) :=
 \xi\left(\delta_{R_0^{-1}}(z-\omega_i)\right),
 \qquad
 \eta_i(z)
 :=
 \eta\left(\delta_{R_i^{-1}}(z-\omega_i)\right).
 \]
 Observe that the supports of $\nabla_\gamma \xi_i$ and $\nabla_\gamma \eta_i$ are contained in $B_d(\omega_i,2R_0)\setminus B_d(\omega_i,R_0)$
 and $B_d(\omega_i,R_i)\setminus B_d(\omega_i,R_i/2),$
 respectively. If $i$ is large enough so that $4 R_0 \leq R_i$, then we have
 \begin{align*}
 	& \Bigg| \int_{\R^N} |\nabla_\gamma u_i|^2 \dz
 	-\int_{\R^N} |\nabla_\gamma(\xi_i u_i)|^2 \dz
 	-\int_{\R^N} |\nabla_\gamma(\eta_i u_i)|^2 \dz \Bigg|  \\
 	&= \Bigg| \int_{\R^N} |\nabla_\gamma u_i|^2\dz -\int_{\R^N}\left(
 	\xi_i^2|\nabla_\gamma u_i|^2
 	+2\xi_i u_i \nabla_\gamma\xi_i\cdot\nabla_\gamma u_i
 	+|u_i|^2|\nabla_\gamma\xi_i|^2\right)\dz    \\
 	&\quad-\int_{\R^N} \left(\eta_i^2|\nabla_\gamma u_i|^2
 	+2\eta_i u_i \nabla_\gamma\eta_i\cdot\nabla_\gamma u_i
 	+|u_i|^2|\nabla_\gamma\eta_i|^2
 	\right)\dz \Bigg|\\
 	&\le \Bigg|\int_{\R^N}|u_i|^2|\nabla_\gamma\xi_i|^2\dz \Bigg| + \Bigg|\int_{\R^N}|u_i|^2|\nabla_\gamma\eta_i|^2\dz \Bigg| + \Bigg|2\int_{\R^N} \left( |\xi_i||\nabla_\gamma\xi_i|+
 	|\eta_i||\nabla_\gamma\eta_i|\right)
 	|\nabla_\gamma u_i||u_i|\dz \Bigg| + \varepsilon,
 \end{align*}
 where we have used \eqref{2.1}. Set
 \[
 I_i^1:=\int_{\R^N}|u_i|^2|\nabla_\gamma\xi_i|^2\dz,
 \qquad I_i^2:=\int_{\R^N}|u_i|^2|\nabla_\gamma\eta_i|^2\dz,
 \]
 and
 \[
 J_i^1 := \int_{\R^N} |\xi_i||\nabla_\gamma\xi_i| |\nabla_\gamma u_i||u_i|\dz \qquad  J_i^2 := \int_{\R^N} |\eta_i||\nabla_\gamma\eta_i| |\nabla_\gamma u_i||u_i| \dz.
 \]
 Therefore,
 \begin{equation} \label{2.2}
 	\Bigg| \int_{\R^N} |\nabla_\gamma u_i|^2\dz
 	-\int_{\R^N} |\nabla_\gamma(\xi_i u_i)|^2\dz
 	-\int_{\R^N} |\nabla_\gamma(\eta_i u_i)|^2\dz \Bigg| \le
 	I_i^1+I_i^2+2J_i^1+ 2J_i^2 + \varepsilon.
 \end{equation}
For $z,w\in B_d(\omega_i,2R_0)\setminus B_d(\omega_i,R_0)$ we have $d(z-w)\le d(z-\omega_i)+d(w-\omega_i)< 4R_0$, so \eqref{2.1} yields
\begin{align*}
	\varepsilon>\int_{B_d(\omega_i,R_i)\setminus B_d(\omega_i,R_0)}\rho_i\dz &\ge\int_{B_d(\omega_i,2R_0)\setminus B_d(\omega_i,R_0)}\int_{B_d(\omega_i,2R_0)\setminus B_d(\omega_i,R_0)}\frac{|u_i(z)|^{\2}|u_i(w)|^{\2}}{d(z-w)^\mu}\dz\dw\\
	&\ge(4R_0)^{-\mu}\left(\int_{B_d(\omega_i,2R_0)\setminus B_d(\omega_i,R_0)}|u_i|^{\2}\dz\right)^2,
\end{align*}
that is,
\begin{equation}\label{2.3a}
	\int_{B_d(\omega_i,2R_0)\setminus B_d(\omega_i,R_0)}|u_i|^{\2}\dz\le \varepsilon^{\frac12}(4R_0)^{\frac{\mu}{2}}.
\end{equation}
In the same way, since $d(z-w)<2R_i$ for $z,w\in B_d(\omega_i,R_i)\setminus B_d(\omega_i,R_i/2)$,
\begin{equation}\label{2.3b}
	\int_{B_d(\omega_i,R_i)\setminus B_d(\omega_i,R_i/2)}|u_i|^{\2}\dz\le \varepsilon^{\frac12}(2R_i)^{\frac{\mu}{2}}.
\end{equation}
First, we estimate the integral $I_i^1$. Assume that $0<\mu\le4$, so that $\2\ge2$. By H\"older's inequality, we have
\[
I_i^1\le\left(\int_{R_0<d(z-\omega_i)<2R_0}|u_i|^{\2}\dz\right)^{\frac{2}{\2}}\left(\int_{R_0<d(z-\omega_i)<2R_0}|\nabla_\gamma\xi_i|^{\frac{2\2}{\2-2}}\dz\right)^{\frac{\2-2}{\2}}
\]
(for $\mu=4$ the last factor is $\|\nabla_\gamma\xi_i\|_{L^\infty}^2$). Since $\omega_i=(0,y_i)$, the change of variables $z=\omega_i+\delta_{R_0}\zeta$ gives
\begin{align*}
\left(\int_{R_0<d(z-\omega_i)<2R_0}|\nabla_\gamma\xi_i|^{\frac{2\2}{\2-2}}\dz\right)^{\frac{\2-2}{\2}}
&=R_0^{-2+\frac{N_\gamma(\2-2)}{\2}}\left(\int_{1<d(\zeta)<2}|\nabla_\gamma\xi|^{\frac{2\2}{\2-2}}\mathrm{d}\zeta\right)^{\frac{\2-2}{\2}}\\
&\le C R_0^{-2+\frac{N_\gamma(\2-2)}{\2}}.
\end{align*}
Combining this with \eqref{2.3a}, we obtain
\[
I_i^1\le C\varepsilon^{\frac{1}{\2}}R_0^{\frac{\mu}{\2}-2+\frac{N_\gamma(\2-2)}{\2}}=C\varepsilon^{\frac{1}{\2}}.
\]
Let $\theta=\frac{\2}{\mu}$, which lies in $(0,1)$ since $\2<2<\mu$. By H\"older's inequality,
 \[
 I_i^1\le\left(\int_{R_0<d(z-\omega_i)<2R_0}|\nabla_\gamma\xi_i|^{2N_\gamma}\dz\right)^{\frac{1}{N_\gamma}}\|u_i\|_{L^{\2}(R_0<d(z-\omega_i)<2R_0)}^{2\theta}\|u_i\|_{L^{2^*_\gamma}(\R^N)}^{2(1-\theta)}.
 \]
 As before, the change of variables $z=\omega_i+\delta_{R_0}\zeta$ gives
 \[
 \left(\int_{R_0<d(z-\omega_i)<2R_0}|\nabla_\gamma\xi_i|^{2N_\gamma}\dz\right)^{\frac{1}{N_\gamma}}=R_0^{-1}\left(\int_{1<d(\zeta)<2}|\nabla_\gamma\xi|^{2N_\gamma}\mathrm{d}\zeta\right)^{\frac{1}{N_\gamma}}\le CR_0^{-1}.
 \]
 Using this, \eqref{2.3a} and the boundedness of $\{u_i\}$ in $L^{2^*_\gamma}(\R^N)$, we obtain
 \[
 I_i^1\le CR_0^{-1}\Big(\varepsilon^{\frac12}(4R_0)^{\frac\mu2}\Big)^{\frac{2\theta}{\2}}=CR_0^{-1}\,\varepsilon^{\frac1\mu}(4R_0)=C\varepsilon^{\frac1\mu}.
 \]
 Thus $I_i^1\le C\varepsilon^\tau$, where $\tau:=\frac{1}{\2}$ if $0<\mu\le4$ and $\tau:=\frac1\mu$ if $4<\mu<N_\gamma$. The estimate for $I_i^2$ follows exactly as for $I_i^1$ and using \eqref{2.3b}, we have $I_i^2\le C\varepsilon^{\tau}$, with $C$ independent of $i$, $R_i$ and $\varepsilon$. It remains to estimate $J_i^1$ and $J_i^2$. By H\"older's inequality and using the estimate of $I_i^1$, it follows that
 \[
 J_i^1\le\left(\int_{R_0<d(z-\omega_i)<2R_0}|\nabla_\gamma u_i|^2\dz\right)^{\frac12} \left(\int_{R_0<d(z-\omega_i)<2R_0} |u_i|^2|\nabla_\gamma \xi_i|^2 dz\right)^{\frac12}\le C\varepsilon^{\frac{1+\tau}{2}}. 
 \]
Similarly, using H\"older's inequality, we can get
\[ J_i^2\le C\varepsilon^{\frac{1+\tau}{2}}. \]		
Now, combining the above estimates with \eqref{2.1}, \eqref{2.2} and using the fact that $4R_0 \le R_i$, we obtain
	\begin{equation} \label{2.3}
		\Bigg| \int_{\R^N} |\nabla_\gamma u_i|^2\dz
		-\int_{\R^N} |\nabla_\gamma u_i^1|^2\dz
		-\int_{\R^N} |\nabla_\gamma u_i^2|^2\dz \Bigg| \le C \varepsilon^{\tau}, 
	\end{equation}
	where $u_i^1:= \xi_i u_i$ and $u_i^2:= \eta_i u_i$.
	Set $$ \|u\|_{\gamma,\mu}^{2\2} = \int_{\R^N} \int_{\R^N} \frac{ |u(z)|^{\2} |u(w)|^{\2}}{d(z-w)^\mu} \dz \dw.$$ We show that
	\begin{equation}\label{2.4}
		\Bigg| \|u_i\|_{\gamma,\mu}^{2\2} - \|u_i^1\|_{\gamma,\mu}^{2\2} -\|u_i^2\|_{\gamma,\mu}^{2\2} \Bigg| \le C\varepsilon +o_i(1),
	\end{equation}
	for some $C>0$ and all sufficiently large $i$.
	Since $u_i^1=u_i$ in $B_d(\omega_i,R_0)$, $u_i^2=u_i$ in
	$B_d^c(\omega_i,R_i)$, and
	\[\int_{B_d(\omega_i,R_i) \setminus B_d(\omega_i,R_0)}\rho_i\dz < \varepsilon,
	\]
	by \eqref{2.1}, it is enough to estimate the nonlocal interaction term
	\begin{equation}\label{2.7}
		\int_{d(z-\omega_i) < R_0} \left( \int_{d(w-\omega_i) > R_i} \frac{|u_i(w)|^{\2}}{d(z-w)^\mu} \dw \right) |u_i(z)|^{\2} \dz \le C\varepsilon,
	\end{equation}
	for large $i$.
	To this end, since $\{u_i\}$ is bounded in $L^{2^*_\gamma}(\R^N)$, applying H\"older's inequality, we obtain
	\begin{align*}
		\int_{d(w-\omega_i) > R_i} \frac{|u_i(w)|^{\2}}{d(z-w)^\mu} \dw &\leq \left( \int_{d(w-\omega_i) > R_i} |u_i(w)|^{2^*_\gamma} \dw \right)^{\frac{2N_\gamma-\mu}{2N_\gamma}} \left( \int_{d(w-\omega_i) > R_i} \frac{1}{d(z-w)^{2N_\gamma}} \dw \right)^{\frac{\mu}{2N_\gamma}}\\
		& \leq C \left( \int_{d(w-\omega_i) > R_i} \frac{1}{d(z-w)^{2N_\gamma}} \dw \right)^{\frac{\mu}{2N_\gamma}}.
	\end{align*}
	Therefore,
	\begin{align*}
		&\int_{d(z-\omega_i) < R_0} \left( \int_{d(w-\omega_i) > R_i} \frac{|u_i(w)|^{\2}}{d(z-w)^\mu} \dw \right) |u_i(z)|^{\2} \dz\\
		& \leq C \int_{d(z-\omega_i) < R_0} \left( \int_{d(w-\omega_i) > R_i} \frac{1}{d(z-w)^{2N_\gamma}} \dw \right)^{\frac{\mu}{2N_\gamma}} |u_i(z)|^{\2} \dz.
	\end{align*}
	Applying H\"older's inequality once again, we infer
	\begin{align*}
		& \int_{d(z-\omega_i) < R_0} \left( \int_{d(w-\omega_i) > R_i} \frac{1}{d(z-w)^{2N_\gamma}} \dw \right)^{\frac{\mu}{2N_\gamma}} |u_i(z)|^{\2} \dz\\
		& \leq C \left( \int_{d(z-\omega_i) < R_0} |u_i(z)|^{2^*_\gamma} \dz \right)^{\frac{2N_\gamma-\mu}{2N_\gamma}} \left[ \int_{d(z-\omega_i) < R_0} \left( \int_{d(w-\omega_i) > R_i} \frac{1}{d(z-w)^{2N_\gamma}} \dw \right) \dz \right]^{\frac{\mu}{2N_\gamma}}\\
		& \leq C \left[ \int_{d(z-\omega_i) < R_0} \left( \int_{d(w-\omega_i) > R_i} \frac{1}{d(z-w)^{2N_\gamma}} \dw \right) \dz \right]^{\frac{\mu}{2N_\gamma}},
	\end{align*}
	since $\{u_i\}$ is bounded in $L^{2^*_\gamma}(\R^N)$.
	Now, let $d(z-\omega_i)<R_0$ and $d(w-\omega_i)>R_i$. By triangle inequality,
		\[
		d(z-w)\ge d(w-\omega_i)-d(z-\omega_i)\ge d(w-\omega_i)-R_0\ge \tfrac12 d(w-\omega_i),
		\]
		since $R_i\ge 4R_0$. Using the above estimate, we obtain
		\begin{align*}
			\int_{d(z-\omega_i) < R_0} \left( \int_{d(w-\omega_i) > R_i} \frac{1}{d(z-w)^{2N_\gamma}} \dw \right) \dz 
			& \leq C \int_{d(z-\omega_i) < R_0} \left( \int_{d(w-\omega_i) > R_i} \frac{1}{(d(w-\omega_i)- R_0)^{2N_\gamma}} \dw \right) \dz \\
			& \leq C \int_{d(w-\omega_i) > R_i} \frac{1}{(d(w-\omega_i)- R_0)^{2N_\gamma}} \dw.
		\end{align*}
		Using the polar coordinate formula for the homogeneous norm, we obtain
		\begin{align*}
			\int_{d(w-\omega_i) > R_i} \frac{1}{(d(w-\omega_i)- R_0)^{2N_\gamma}} \dw
			& \le C \int_{R_i}^\infty \frac{r^{N_\gamma-1}}{(r- R_0)^{2N_\gamma}} \mathrm{d}r 
			\le \frac{C}{R_i^{N_\gamma}}.
		\end{align*}
		Since $R_i\to \infty$ as $i \to \infty$, there exists $i_\varepsilon \in \mathbb{N}$ such that 
		\[  \int_{d(z-\omega_i) < R_0} \left( \int_{d(w-\omega_i) > R_i} \frac{1}{d(z-w)^{2N_\gamma}} \dw \right) \dz \le \int_{d(w-\omega_i) > R_i} \frac{1}{(d(w-\omega_i)- R_0)^{2N_\gamma}} \dw \le C\varepsilon, \quad \text{ for } i \ge i_\varepsilon. \]
		Therefore, \eqref{2.4} and \eqref{2.7} follow. Without loss of generality, we assume that
		\[
		\|u_i^1\|_{\gamma,\mu}^{2\2} \to \alpha,
		\qquad
		\|u_i^2\|_{\gamma,\mu}^{2\2} \to \beta,
		\]
		and $0 \le \alpha, \beta \le 1$, $\alpha + \beta =1$. Arguing as above and using \eqref{2.1} and \eqref{2.7}, we obtain
		\begin{align*}
			\Bigg| \|\nabla_\gamma u_i^1\|_{L^2(\R^N)}^2 + \|u_i^1\|_{\gamma,\mu}^{2\2} - \kappa \Bigg| \le C \varepsilon \quad \text{ and } \Bigg| \|\nabla_\gamma u_i^2\|_{L^2(\R^N)}^2 + \|u_i^2\|_{\gamma,\mu}^{2\2} - (L- \kappa )\Bigg| \le C \varepsilon,
		\end{align*}
		where $\kappa \in (0,L)$. If possible $\|u_i^1\|_{\gamma,\mu}^{2\2} \to \alpha=0$, then from the above estimate and choosing $\varepsilon < \frac{\kappa}{2C}$ for $i$ sufficiently large, we deduce that $$ \|\nabla_\gamma u_i^1\|_{L^2(\R^N)}^2 \ge \frac{\kappa}{2} >0. $$ 
		Combining with \eqref{2.3} and using $\|u_i^2\|_{\gamma,\mu}^{2\2} \to \beta =1$, we have
		\[  S_{H,L,\gamma} \ge  S_{H,L,\gamma} + \frac{\kappa}{2} - o_i(1), \]
		where $o_i(1) \to 0$ as $i\to \infty$, this is not possible. Similarly, $\alpha=1$ is not possible.
		Therefore $ 0<\alpha <1$ and $0< \beta <1$, from \eqref{2.3}, we obtain
		\[
		S_{H,L,\gamma}\ge S_{H,L,\gamma}
		\left( \alpha^{\frac{1}{\2}}+\beta^{\frac{1}{\2}} \right).
		\]
		Since $0<\frac{1}{\2}<1$, $\alpha+\beta=1,$ and 
		$0<\alpha,\beta<1$,
		we have $\alpha^{\frac{1}{\2}}+\beta^{\frac{1}{\2}}
		>1.$ Hence,
		\[
		S_{H,L,\gamma} > S_{H,L,\gamma},
		\]
		which is impossible. Therefore, dichotomy cannot occur.
\end{proof}
Since the vanishing and dichotomy alternatives have been excluded, only the concentration condition (ii) remains. Hence there exists a sequence $\{\omega_i\}\subset\{0\}\times\R^n$
such that for every $\varepsilon>0$, there exists $R_\varepsilon>0$ satisfying
\begin{equation}\nonumber
	\int_{B_d^c(\omega_i,R_\varepsilon)} \rho_i(z)\dz < \varepsilon,
\end{equation}
for all sufficiently large $i$. We claim that the sequence $\{\omega_i\}$ must be a bounded sequence in $\R^N$. Assume by contradiction that $\{\omega_i\}$ is unbounded. Then, up to a subsequence, $d(\omega_i) \to\infty.$

Let $z\in B_d(0,1)$. Since $d(z)\le1$ and $d(\omega_i)\to\infty$, the triangle inequality gives
$d(z-\omega_i)\ge d(\omega_i)-d(z)
\ge d(\omega_i)-1 \to\infty.$
Hence, $B_d(0,1)\subset B_d^c(\omega_i,R_\varepsilon)$
for all sufficiently large $i$. For large $i$, we have
\[
\int_{B_d(0,1)} \rho_i(z)\dz \le
\int_{B_d^c(\omega_i,R_\varepsilon)}
\rho_i(z)\dz< \varepsilon.
\]
Using \eqref{2.0}, we obtain $\frac{1}{2}\le \varepsilon,$
which is impossible for $\varepsilon$ sufficiently small.
Hence $\{\omega_i\}$ is bounded in $\R^N$. Thus, there exists $M>0$ such that $d(\omega_i)\le M,$ for all $i\in\mathbb N.$ Let $R> R_\varepsilon+M$. If $z\in B_d^c(0,R)$, then, using triangle inequality,
\[
d(z-\omega_i)\ge d(z)-d(\omega_i) \ge d(z)-M>R_\varepsilon.
\]
Hence $B_d^c(0,R)\subset B_d^c(\omega_i,R_\varepsilon)$ and therefore
\begin{equation} \label{2.5}
	\int_{B_d^c(0,R)}\rho_i(z)\dz
	\le
	\int_{B_d^c(\omega_i,R_\varepsilon)}\rho_i(z)\dz
	<\varepsilon,
\end{equation}
for all sufficiently large $i$. 

Since $\{u_i\}$ is bounded in $D^{1,2}_\gamma(\R^N)$, there exist $u\in D^{1,2}_\gamma(\R^N)$ and a subsequence, still denoted by $\{u_i\}$, such that $u_i\rightharpoonup u$ weakly in  $D^{1,2}_\gamma(\R^N),$ and $u_i(z)\to u(z)$ a.e. in $\R^N.$ 

\begin{lem}\label{lem2.6}
	Let $\{u_i\}_i$ be a bounded sequence in $\D$ such that 
	\begin{equation} \label{concentration1}
		\int_{B_d^c(0,R)} \left( \int_{\R^N} \frac{|u_i(w)|^{\2}}{d(z-w)^\mu} \dw \right) |u_i(z)|^{\2} \dz \le \varepsilon(R),
	\end{equation}
	where $\varepsilon(R) \to 0$ if $R \to \infty$. Suppose that, up to a subsequence, $u_i \rightharpoonup u$ in $\D$ and $u_i\to u$ a.e. in $\R^N$. Then, up to a further subsequence,
	\[  \left( \int_{\R^N} \frac{|u_i(w)|^{\2}}{d(z-w)^\mu}\dw \right) |u_i(z)|^{\2} \to \left( \int_{\R^N} \frac{|u(w)|^{\2}}{d(z-w)^\mu} \dw\right) |u(z)|^{\2} \quad \text{ a.e.}  \]
\end{lem}
\begin{proof}
	Define the integral operator
	\[   I_\mu(u) (z) = \int_{\R^N} \frac{u(w)}{d(z-w)^\mu} \dw. \]
	We show that $I_\mu (|u_i|^{\2}) (z) |u_i(z)|^{\2} \to  I_\mu (|u|^{\2}) (z) |u(z)|^{\2}$ in measure to ensure the existence of a pointwise convergent subsequence. Since $u_i \to u$ a.e. in $\R^N$, Fatou's lemma together with \eqref{concentration1} yields 
	\begin{equation}\label{concentration2}
		\int_{B_d^c(0,R)} \left( \int_{\R^N} \frac{|u (w)|^{\2}}{d(z-w)^\mu} \dw \right) |u(z)|^{\2} \dz \le \varepsilon(R).
	\end{equation}
	For any $l>0$, observe that
	\begin{align}
		&\left| \left\{ \left| I_\mu(|u_i|^{\2})(z) |u_i(z)|^{\2} - I_\mu(|u|^{\2})(z) |u(z)|^{\2} \right| \ge 10 l\right\} \right| \nonumber\\
		& \le \left| \left\{ \left| I_\mu(|u_i|^{\2})(z) |u_i(z)|^{\2} - I_\mu(|u_i|^{\2})(z) |u_i(z)|^{\2} \chi_{B_d(0,R)}(z) \right| \ge 2 l \right\} \right| \nonumber\\
		& + \left| \left\{ \left| I_\mu(|u_i|^{\2} )(z) |u_i(z)|^{\2} \chi_{B_d(0,R)}(z) - I_\mu(|u_i|^{\2} \chi_{B_d(0,R)} )(z) |u_i(z)|^{\2} \chi_{B_d(0,R)}(z) \right| \ge 2 l \right\} \right| \nonumber\\
		& + \left| \left\{ \left|  I_\mu(|u_i|^{\2} \chi_{B_d(0,R)} )(z) |u_i(z)|^{\2} \chi_{B_d(0,R)}(z) - I_\mu(|u|^{\2} \chi_{B_d(0,R)} )(z) |u(z)|^{\2} \chi_{B_d(0,R)}(z) \right| \ge 2 l \right\} \right| \nonumber\\
		& + \left| \left\{ \left|  I_\mu(|u|^{\2} \chi_{B_d(0,R)} )(z) |u(z)|^{\2} \chi_{B_d(0,R)}(z) - I_\mu(|u|^{\2} )(z) |u(z)|^{\2} \chi_{B_d(0,R)}(z)  \right| \ge 2 l \right\} \right| \nonumber\\
		& + \left| \left\{ \left| I_\mu(|u|^{\2})(z) |u(z)|^{\2} \chi_{B_d(0,R)}(z) - I_\mu(|u|^{\2})(z) |u(z)|^{\2}  \right| \ge 2 l \right\} \right|.  \nonumber
	\end{align}
	By Chebyshev's inequality together with \eqref{concentration1} and \eqref{concentration2}, we obtain
	\begin{align} \label{2.80}
		&\left| \left\{ \left| I_\mu(|u_i|^{\2})(z) |u_i(z)|^{\2} - I_\mu(|u|^{\2})(z) |u(z)|^{\2} \right|  \ge 10 l \right\} \right| \\
		& \le \frac{ 2\varepsilon(R)}{l} + \left| \left\{ \left|  I_\mu(|u_i|^{\2} \chi_{B_d(0,R)} )(z) |u_i(z)|^{\2}  - I_\mu(|u|^{\2} \chi_{B_d(0,R)} )(z) |u(z)|^{\2} \right|  \ge 2 l \right\} \cap B_d(0,R)\right|. \nonumber
	\end{align}
	It remains to estimate the second term on the right-hand side of \eqref{2.80}.
	We first prove that 
	\begin{equation}\label{2.81}
		I_\mu(|u_i|^{\2} \chi_{B_d(0,R)} )(z) \to I_\mu(|u|^{\2} \chi_{B_d(0,R)} )(z) \quad \text{ in measure on } B_d(0,R).
	\end{equation}
	Denote
	\[    I_\mu^K(u)(z) := \int_{B_d^c(z,K)} \frac{u(w)}{d(z-w)^\mu} \dw. \]
	Since $\{u_i\}$ is bounded in $L^{2_\gamma^*}(\R^N)$, we have $|u_i|^{2_{\gamma,\mu}^*} \rightharpoonup |u|^{2_{\gamma,\mu}^*}$ in
	$L^{\frac{2N_\gamma}{2N_\gamma-\mu}}(\R^N)$. Hence,
	\[ I_\mu^K(|u_i|^{2^*_{\gamma,\mu}} \chi_{B_d(0,R)})(z) \to I_\mu^K(|u|^{2^*_{\gamma,\mu}} \chi_{B_d(0,R)})(z) \quad\text{as }i\to\infty, \]
	because the function $$ d(z-w)^{-\mu}  \chi_{B_d^c(z,K)}(w) \chi_{B_d(0,R)}(w) \in L^{\frac{2N_\gamma}{\mu}}(\R^N),$$
	for all fixed $z\in\R^N$ and $K>0$. Therefore, 
	\[ I_\mu^K(|u_i|^{2^*_{\gamma,\mu}} \chi_{B_d(0,R)})(z) \to I_\mu^K(|u|^{2^*_{\gamma,\mu}} \chi_{B_d(0,R)})(z) \quad \text{ locally in measure.}\]
	That is, for every $t >0$, we have
	\begin{equation}\label{2.12}
		\left| \left\{  \left| I_\mu^K(|u_i|^{2^*_{\gamma,\mu}} \chi_{B_d(0,R)})(z) - I_\mu^K(|u|^{2^*_{\gamma,\mu}} \chi_{B_d(0,R)})(z) \right| \ge t \right\}
		\cap B_d(0,R) \right| = o_i(1),
	\end{equation}
	where $o_i(1) \to 0$ as $i \to \infty$.
	On the other hand, again using the boundedness of $u_i$, we have
	\begin{align}
		& \left\| I_\mu(|u_i|^{\2} \chi_{B_d(0,R)})(z) - I_\mu^K (|u_i|^{\2} \chi_{B_d(0,R)})(z) \right\|_{L^1(\R^N)} \nonumber\\
		&= \int_{\R^N} \left| \int_{B_d(z,K)}
		\frac{|u_i(w)|^{2_{\gamma,\mu}^*} \chi_{B_d(0,R)}(w)}
		{d(z-w)^\mu}\dw \right| \dz \nonumber \\
		&\le \left\| \int_{B_d(w, K)} \frac{\dz}{d(z-w)^\mu} \right\|_{L^\infty(\R^N)} \int_{\R^N} |u_i(z)|^{2_{\gamma,\mu}^*} \chi_{B_d(0,R)}(z) \dz \nonumber\\
		& \le C \|u_i\|_{L^{2^*_\gamma}(B_d(0,R))}^{\2}  K^{N_\gamma-\mu} \le C K^{N_\gamma-\mu} \to 0, \nonumber
	\end{align}
	for every fixed $R$ as $K \to 0$. That is,
	\begin{equation*}
		\left\| I_\mu(|u_i|^{\2} \chi_{B_d(0,R)})(z) - I_\mu^K (|u_i|^{\2} \chi_{B_d(0,R)})(z) \right\|_{L^1(\R^N)} \le O(K).
	\end{equation*}
	Similarly, we can derive the analogous statement for $u$,
	\begin{equation}\label{2.83}
		\left\| I_\mu(|u|^{\2} \chi_{B_d(0,R)})(z) - I_\mu^K (|u|^{\2} \chi_{B_d(0,R)})(z) \right\|_{L^1(\R^N)} \le O(K).
	\end{equation}
	Combining \eqref{2.12}-\eqref{2.83}, for any $t>0$, we obtain 
	\begin{align*}
		& \left| \left\{ \left|  I_\mu(|u_i|^{\2} \chi_{B_d(0,R)} )(z)  - I_\mu(|u|^{\2} \chi_{B_d(0,R)} )(z)  \right|  \ge 3 t \right\} \cap B_d(0,R)\right| \\
		& \le \left| \left\{ \left|  I_\mu(|u_i|^{\2} \chi_{B_d(0,R)} )(z)  - I_\mu^K(|u_i|^{\2} \chi_{B_d(0,R)} )(z) \right|  \ge  t \right\} \cap B_d(0,R)\right| \\
		& + \left| \left\{ \left|  I_\mu^K(|u_i|^{\2} \chi_{B_d(0,R)} )(z)  - I_\mu^K(|u|^{\2} \chi_{B_d(0,R)} )(z) \right|  \ge  t \right\} \right| \\
		& + \left| \left\{ \left|  I_\mu^K(|u|^{\2} \chi_{B_d(0,R)} )(z)  - I_\mu(|u|^{\2} \chi_{B_d(0,R)} )(z) \right|  \ge  t \right\} \right| \\
		& \le 2\frac{O(K)}{t} + o_i(1),
	\end{align*}
	and therefore \eqref{2.81} follows. To estimate the second term in \eqref{2.80}, we first note that
	\begin{align}
		&\left| \left\{ \left|
		I_\mu\bigl(|u_i|^{2_{\gamma,\mu}^*}\chi_{B_d(0,R)}\bigr)(z)\,|u_i(z)|^{2_{\gamma,\mu}^*} -I_\mu\bigl(|u|^{2_{\gamma,\mu}^*}\chi_{B_d(0,R)}\bigr)(z) \,|u_i(z)|^{2_{\gamma,\mu}^*} \right| \ge 2l \right\}
		\cap B_d(0,R) \right| \nonumber \\
		&\le \left| \left\{ \left| I_\mu\bigl(|u_i|^{2_{\gamma,\mu}^*}\chi_{B_d(0,R)}\bigr)(z)-I_\mu\bigl(|u|^{2_{\gamma,\mu}^*}\chi_{B_d(0,R)}\bigr)(z) \right||u_i|^{2_{\gamma,\mu}^*} \ge l \right\} \cap B_d(0,R) \right| \nonumber \\
		&\quad+ \left| \left\{ I_\mu\bigl(|u|^{2_{\gamma,\mu}^*}\chi_{B_d(0,R)}\bigr)(z) \, \bigl||u_i|^{2_{\gamma,\mu}^*} -|u|^{2_{\gamma,\mu}^*}\bigr|
		\ge l \right\} \cap B_d(0,R) \right|. \label{2.00}
	\end{align}
	It is therefore enough to show that each term on the right-hand side of
	\eqref{2.00} converges to zero in measure on $B_d(0,R)$.
	We first prove that
	\[
	\left(I_\mu\bigl(|u_i|^{2_{\gamma,\mu}^*}\chi_{B_d(0,R)}\bigr)(z)- I_\mu\bigl(|u|^{2_{\gamma,\mu}^*}\chi_{B_d(0,R)}\bigr)(z)\right)|u_i|^{2_{\gamma,\mu}^*}\longrightarrow0
	\quad\text{in measure on }B_d(0,R).
	\]
	To this end, let $l, M_1 >0$. Then
	\begin{align*}
		&\left| \left\{ \left| I_\mu\bigl(|u_i|^{2_{\gamma,\mu}^*}\chi_{B_d(0,R)}\bigr)(z)-I_\mu\bigl(|u|^{2_{\gamma,\mu}^*}\chi_{B_d(0,R)}\bigr)(z) \right|\,|u_i(z)|^{2_{\gamma,\mu}^*}\ge l
		\right\} \cap B_d(0,R) \right| \\
		&\le \left| \left\{
		\left|I_\mu\bigl(|u_i|^{2_{\gamma,\mu}^*}\chi_{B_d(0,R)}\bigr)(z)-I_\mu\bigl(|u|^{2_{\gamma,\mu}^*}\chi_{B_d(0,R)}\bigr)(z)\right|\,|u_i(z)|^{2_{\gamma,\mu}^*}\ge l,\,
		|u_i(z)|^{2_{\gamma,\mu}^*}\le M_1
		\right\}\cap B_d(0,R) \right| \\
		&\quad+ \left| \left\{ |u_i(z)|^{2_{\gamma,\mu}^*}>M_1
		\right\} \cap B_d(0,R) \right| \\
		&\le \left| \left\{ \left|I_\mu\bigl(|u_i|^{2_{\gamma,\mu}^*}\chi_{B_d(0,R)}\bigr)(z)-I_\mu\bigl(|u|^{2_{\gamma,\mu}^*}\chi_{B_d(0,R)}\bigr)(z)\right| \ge \frac{l}{M_1} \right\} \cap B_d(0,R)
		\right| + \frac{1}{M_1} \int_{B_d(0,R)}
		|u_i(z)|^{2_{\gamma,\mu}^*}\dz.
	\end{align*}
	Since $ I_\mu\bigl(|u_i|^{2_{\gamma,\mu}^*}\chi_{B_d(0,R)}\bigr)(z) \to I_\mu\bigl(|u|^{2_{\gamma,\mu}^*}\chi_{B_d(0,R)}\bigr)(z)$ in measure on $B_d(0,R)$ by \eqref{2.81}, the first term converges to zero as $i\to\infty$ for every fixed $M_1>0$.
	Moreover, since $2_{\gamma,\mu}^*<2_\gamma^*$ and $\{u_i\}$ is bounded in $\D$, the Sobolev embedding yields
	\[
	\int_{B_d(0,R)} |u_i(z)|^{2_{\gamma,\mu}^*}\dz \le C,
	\]
	for some constant $C>0$ independent of $i$.
	Hence,
	\[
	\limsup_{i\to \infty} \left| \left\{
	\left| I_\mu\bigl(|u_i|^{2_{\gamma,\mu}^*}\chi_{B_d(0,R)}\bigr)(z)-I_\mu\bigl(|u|^{2_{\gamma,\mu}^*}\chi_{B_d(0,R)}\bigr)(z) \right|\,|u_i(z)|^{2_{\gamma,\mu}^*}\ge l
	\right\} \cap B_d(0,R) \right| \le \frac{C}{M_1}.
	\]
	Since $M_1>0$ is arbitrary, letting $M_1\to\infty$ yields
	\[
	\left( \left| I_\mu\bigl(|u_i|^{2_{\gamma,\mu}^*}\chi_{B_d(0,R)}\bigr)(z)-I_\mu\bigl(|u|^{2_{\gamma,\mu}^*}\chi_{B_d(0,R)}\bigr)(z) \right|\right)|u_i|^{2_{\gamma,\mu}^*}\longrightarrow0
	\quad\text{in measure on }B_d(0,R).
	\]
	It remains to estimate the second term on the right-hand side of \eqref{2.00}. Arguing as above, let $M_2>0$. Then
	\begin{align*}
		&\left| \left\{ I_\mu\bigl(|u|^{2_{\gamma,\mu}^*}\chi_{B_d(0,R)}\bigr)(z)
		\, \left||u_i(z)|^{2_{\gamma,\mu}^*}
		-|u(z)|^{2_{\gamma,\mu}^*}\right| \ge l \right\}
		\cap B_d(0,R) \right| \\
		&\le \left| \left\{
		I_\mu\bigl(|u|^{2_{\gamma,\mu}^*}\chi_{B_d(0,R)}\bigr)(z) \, \left||u_i(z)|^{2_{\gamma,\mu}^*}
		-|u(z)|^{2_{\gamma,\mu}^*}\right|
		\ge l,\;
		I_\mu\bigl(|u|^{2_{\gamma,\mu}^*}\chi_{B_d(0,R)}\bigr)(z) \le M_2 \right\} \cap B_d(0,R) \right| \\
		&\quad+ \left| \left\{
		I_\mu\bigl(|u|^{2_{\gamma,\mu}^*}\chi_{B_d(0,R)}\bigr)(z) >M_2 \right\} \cap B_d(0,R) \right| \\
		&\le \left| \left\{ \left||u_i(z)|^{2_{\gamma,\mu}^*}
		-|u(z)|^{2_{\gamma,\mu}^*}\right| \ge \frac{l}{M_2}
		\right\} \cap B_d(0,R) \right| + \frac{1}{M_2} \int_{B_d(0,R)} I_\mu\bigl(|u|^{2_{\gamma,\mu}^*}\chi_{B_d(0,R)}\bigr)(z) \dz.
	\end{align*}
	Since $u_i\to u$ almost everywhere in $\R^N$, it follows that
	$|u_i|^{2_{\gamma,\mu}^*}\to |u|^{2_{\gamma,\mu}^*}
	\quad\text{in measure on }B_d(0,R).$
	Hence, for every fixed $M_2>0$,
	\[
	\left| \left\{ \left||u_i(z)|^{2_{\gamma,\mu}^*}
	-|u(z)|^{2_{\gamma,\mu}^*}\right| \ge \frac{l}{M_2} \right\}
	\cap B_d(0,R) \right| =o_i(1).
	\]
	On the other hand, by the Grushin Hardy-Littlewood-Sobolev inequality \cite[Theorem 3]{Kanungo},
	\[
	I_\mu\bigl(|u|^{2_{\gamma,\mu}^*}\chi_{B_d(0,R)}\bigr)
	\in L^{\frac{2N_\gamma}{\mu}}(\R^N).
	\]
	Since $\frac{2N_\gamma}{\mu}>1$ and $B_d(0,R)$ has finite measure, we have $ I_\mu\bigl(|u|^{2_{\gamma,\mu}^*}\chi_{B_d(0,R)}\bigr) \in L^1(B_d(0,R))$. Therefore, by Chebyshev's inequality,
	\begin{align*}
		&\limsup_{i\to\infty} \left| \left\{
		I_\mu\bigl(|u|^{2_{\gamma,\mu}^*}\chi_{B_d(0,R)}\bigr) \left||u_i(z)|^{2_{\gamma,\mu}^*}
		-|u(z)|^{2_{\gamma,\mu}^*}\right| \ge l \right\} \cap B_d(0,R)
		\right| \\
		&\quad \le \frac{1}{M_2} \int_{B_d(0,R)} I_\mu\bigl(|u|^{2_{\gamma,\mu}^*}\chi_{B_d(0,R)}\bigr)\dz.
	\end{align*}
	Since $M_2>0$ is arbitrary, letting $M_2\to\infty$ yields
	\[
	I_\mu\bigl(|u|^{2_{\gamma,\mu}^*}\chi_{B_d(0,R)}\bigr) \left(|u_i(z)|^{2_{\gamma,\mu}^*}
	-|u(z)|^{2_{\gamma,\mu}^*}\right)
	\longrightarrow0
	\quad\text{in measure on }B_d(0,R).
	\]
	Combining this with the previous convergence result and \eqref{2.00}, we obtain
	\[
	I_\mu\bigl(|u_i|^{2_{\gamma,\mu}^*}\chi_{B_d(0,R)}\bigr)
	|u_i|^{2_{\gamma,\mu}^*}
	-
	I_\mu\bigl(|u|^{2_{\gamma,\mu}^*}\chi_{B_d(0,R)}\bigr)
	|u|^{2_{\gamma,\mu}^*}
	\longrightarrow0
	\quad\text{in measure on }B_d(0,R).
	\]
	Together with \eqref{2.80}, this yields
	\[
	I_\mu(|u_i|^{2_{\gamma,\mu}^*})|u_i|^{2_{\gamma,\mu}^*
	}
	\longrightarrow
	I_\mu(|u|^{2_{\gamma,\mu}^*})|u|^{2_{\gamma,\mu}^*}
	\quad\text{in measure on }\R^N,
	\]
	which completes the proof.
\end{proof}

The following nonlocal Br\'ezis-Lieb type lemma will play a crucial role in the proof of the second concentration-compactness lemma (see, e.g., \cite[Lemma 5]{Kanungo}).
\begin{lem}
	\label{lem2.3}
	Let $0<\mu<N_\gamma$, and let
	$\{u_i\}$ be a bounded sequence in
	$L^{2_\gamma^*}(\R^N)$ such that
	$u_i\to u $ a.e. in $\R^N.$
	Then
	\begin{align*}
		&\int_{\R^N}\left(\int_{\R^N}\frac{|u_i(w)|^{\2}}{d(z-w)^\mu}\dw\right)|u_i(z)|^{\2}\dz -
		\int_{\R^N}\left(\int_{\R^N}
		\frac{|u_i(w)-u(w)|^{\2}}{d(z-w)^\mu}\dw\right)
		|u_i(z)-u(z)|^{\2}\dz\\
		&\to\int_{\R^N}\left(\int_{\R^N}
		\frac{|u(w)|^{\2}}{d(z-w)^\mu}\dw\right)
		|u(z)|^{\2}\dz,
	\end{align*}
	as $i\to\infty$.
\end{lem}
Lions proved the original version of the following Lemma in the Euclidean framework \cite[Lemma I.2]{Lions3}. As observed in \cite{Lions3}, the proof only relies on measure-theoretic arguments and therefore remains valid on arbitrary measure spaces. Thus, it applies to the present Grushin setting without modification, and we omit the proof.
\begin{lem}
	\label{lem2.4}
	Let $\nu$ and $\zeta$ be two bounded nonnegative measures on $\R^N$ satisfying for some constant $C_0 \geq 0$ 
	\[   \left( \int_{\R^N} |\varphi|^{q} \mathrm{d}\nu \right)^{\frac{1}{q}} \leq C_0 \left( \int_{\R^N} |\varphi|^2 \mathrm{d} \zeta \right)^{\frac{1}{2}}, \quad \forall \ \varphi \in C_0^\infty(\R^N), \]
	where $2< q \le \infty$.
	Then, there exist at most countable set $J$ and families $\{z_j\}_{j\in J}$ of distinct points in $\R^N$, $\{\nu_j\}_{j\in J}$ in $(0,\infty)$ such that
	\begin{align*}
		\nu  = \sum_{j\in J} \nu_j \delta_{z_j}, \quad 
		\zeta \geq C_0^{-2}\sum_{j\in J } \nu_j^{\frac{2}{q}} \delta_{z_j}.
	\end{align*}
\end{lem}  
We now establish the second concentration-compactness lemma adapted to the Grushin-Choquard framework. This result describes the possible loss of compactness of bounded sequences in $D^{1,2}_\gamma(\R^N)$ through concentration of measures.

\begin{lem}[Second concentration-compactness lemma]
	\label{lem2.5}
	Let $\{u_i\}\subset D^{1,2}_\gamma(\R^N)$ be a bounded sequence such that $u_i \rightharpoonup u$ weakly in  $D^{1,2}_\gamma(\R^N),$ and $u_i(z)\to u(z)$ a.e. in  $\R^N.$ Assume that the sequence $\{\rho_i\}$ is tight in the sense that for every $\varepsilon>0$, there exists $R>0$ such that
	\[
	\int_{B_d^c(0,R)}\left(
	|\nabla_\gamma u_i|^2+\left(\int_{\R^N}
	\frac{|u_i(w)|^{\2}}{d(z-w)^\mu}\dw\right)
	|u_i(z)|^{\2}\right)\dz<\varepsilon,
	\]
	for all sufficiently large $i$. Suppose that 
	\[
	|\nabla_\gamma u_i|^2\dz \rightharpoonup \zeta
	\quad \text{and} \quad\left(\int_{\R^N}
	\frac{|u_i(w)|^{\2}}{d(z-w)^\mu}\dw\right)
	|u_i(z)|^{\2}\dz\rightharpoonup	\nu,
	\]
	weakly in the sense of measures, where $\zeta$ and $\nu$ are bounded nonnegative measures on $\R^N$. Then, there exist an at most countable index set $J$, a family of distinct points $\{z_j\}_{j\in J}\subset \R^N$, and families of positive numbers $\{\nu_j\}_{j\in J}$ and
	$\{\zeta_j\}_{j\in J}$, such that
	\begin{equation}\label{2.8}
		\nu= \left(\int_{\R^N} \frac{|u(w)|^{\2}}{d(z-w)^\mu}\dw \right)|u(z)|^{\2} \dz + \sum_{j\in J}\nu_j\delta_{z_j},
	\end{equation}
	and
	\begin{equation}\label{2.9}
		\zeta \ge |\nabla_\gamma u|^2 \dz +\sum_{j\in J}\zeta_j\delta_{z_j},
	\end{equation}
	where $\delta_z$ is the Dirac mass concentrated at $z\in \R^N$. Moreover, for every $j\in J$,
	\begin{equation}\label{2.10}
		S_{H,L,\gamma} 
		\nu_j^{\frac{1}{\2}}\le \zeta_j.
	\end{equation}
\end{lem}
\begin{proof}
	Since $\{u_i\}$ is bounded in $D^{1,2}_\gamma(\R^N)$ and
	$u_i \rightharpoonup u$ in $D^{1,2}_\gamma(\R^N)$,
	we define $v_i:=u_i-u.$ Then, $\{v_i\}$ is a bounded sequence in $\D$, $v_i \rightharpoonup 0$ in $D^{1,2}_\gamma(\R^N)$, and $v_i(z)\to0$ a.e. in $\R^N.$ 
	By the Lemma \ref{lem2.3}, in the sense of measures,
	\begin{equation}\nonumber
		|\nabla_\gamma v_i|^2\dz \rightharpoonup
		\widetilde{\zeta}:=
		\zeta-|\nabla_\gamma u|^2\dz,
	\end{equation}
	and
	\begin{equation}\nonumber
		\left(\int_{\R^N}
		\frac{|v_i(w)|^{\2}}{d(z-w)^\mu}\dw
		\right)|v_i(z)|^{\2}\dz\rightharpoonup
		\widetilde{\nu}:=\nu-\left(\int_{\R^N}
		\frac{|u(w)|^{\2}}{d(z-w)^\mu}\dw\right)
		|u(z)|^{\2}\dz.
	\end{equation}
	We note that, by the tightness of $\{\rho_i\}$ and Lemma \ref{lem2.3}, for every $\varepsilon>0$, there exists $R>0$ such that
	\begin{equation}
		\label{2.11}
		\int_{B_d^c(0,R)} \left( \int_{\R^N} \frac{|v_i(w)|^{\2}}{d(z-w)^\mu} \dw \right) |v_i(z)|^{\2} \dz \leq \varepsilon \quad \text{ for all sufficiently large } i.
	\end{equation}
	To prove the possible concentration at finite points, we first show that for all $\varphi \in C^\infty_0(\R^N)$
	\begin{align}
		&\Bigg|\int_{\R^N}\left(\int_{\R^N}\frac{|\varphi(w)v_i(w)|^{\2}}{d(z-w)^\mu}\dw\right)|\varphi(z)v_i(z)|^{\2}\dz \nonumber\\
		& \quad - \int_{\R^N}|\varphi(z)|^{2\2}\left(
		\int_{\R^N}\frac{|v_i(w)|^{\2}}{d(z-w)^\mu}\dw
		\right)|v_i(z)|^{\2}\dz \Bigg| \to 0.
		\nonumber
	\end{align}
	Using the tightness estimate \eqref{2.11}, we just have to prove that for every $M >0$,
	\begin{align} \label{convergence}
		\left(\int_{B_d(0,M)}\frac{|\varphi(w)v_i(w)|^{\2}}{d(z-w)^\mu}\dw\right)|\varphi(z)v_i(z)|^{\2} - |\varphi(z)|^{2\2}\left(
		\int_{B_d(0,M)}\frac{|v_i(w)|^{\2}}{d(z-w)^\mu}\dw
		\right)|v_i(z)|^{\2} \to 0 
	\end{align}
	in $L^1(B_d(0,M))$. To this end, we define
	\[
	A(z,w):=\frac{|\varphi(w)|^{\2}-|\varphi(z)|^{\2}}
	{d(z-w)^\mu} \quad \text{ and } \quad
	\Psi_i(z):=\left(\int_{\R^N}A(z,w)|v_i(w)|^{\2}\dw\right)
	|\varphi(z)v_i(z)|^{\2}.
	\]
	For almost every $z\in \R^N$, there exists $R_0>0$ sufficiently large such that $\operatorname{supp} \varphi \subset B_d(0,R_0)$ and hence
	\begin{equation} \label{2.15}
		\int_{\R^N}A(z,w)|v_i(w)|^{\2}\dw=\int_{B_d(0,R_0)}
		A(z,w)|v_i(w)|^{\2}\dw-|\varphi(z)|^{\2}
		\int_{B_d^c(0,R_0)}
		\frac{|v_i(w)|^{\2}}{d(z-w)^\mu}\dw .
	\end{equation}
	For every fixed $z,$ we observe that
	\[  A(z, \cdot )\in L^r(B_d(0,R_0)) \quad \text{ for } \quad \left\{\begin{aligned}
		&  r < \frac{N_\gamma}{\mu-1}, && \text{ if } \mu>1,\\
		&  1 \le r \le \infty , && \text{ if } \mu \le 1.
	\end{aligned}  \right. \]
	Therefore, we see that
	\[
	\int_{B_d(0,R_0)}A(z,w)|v_i(w)|^{\2} \dw
	\longrightarrow0
	\qquad\text{for a.e. }z\in\mathbb R^N.
	\]
	Indeed, when $\mu>1$, this convergence follows by an argument similar to that used in the proof of \eqref{2.81}.
	For $0< \mu\le1$, since $A(z,\cdot)\in L^{\frac{2N_\gamma}{\mu}}(B_d(0,R_0))$ and $|v_i|^{\2} \rightharpoonup 0$ in $L^{\frac{2N_\gamma}{2N_\gamma-\mu}}(\mathbb R^N)$, the same convergence follows. 
	On the other hand, using Lemma \ref{lem2.6} together with \eqref{2.11}, we get
	\[
	\left(\int_{\R^N}\frac{|v_i(w)|^{\2}}{d(z-w)^\mu}\dw\right)|v_i(z)|^{\2}\longrightarrow 0 \quad \text{ as } i \to \infty,
	\]
	for a.e. $z\in\R^N$. 
	Combining this with \eqref{2.15}, it follows that $\Psi_i(z) \to 0$ a.e. in $\R^N$.
	For some $s>\frac{2N_\gamma}{\mu}$, we have
	\[
	\left(\int_{B_d(0,M)}\left(\int_{B_d(0,R_0)}
	A(z,w)|v_i(w)|^{\2}\dw\right)^s \dz\right)^{1/s}
	\le C \|v_i\|_{L^{2^*_\gamma}(\R^N)}^{\2} \le C.
	\]
	Indeed, if $\mu>2$, we choose $s$ according to the Grushin HLS inequality relation
	$\frac1s=\frac{2N_\gamma-\mu}{2N_\gamma}
	+\frac{\mu-1}{N_\gamma}-1=\frac{\mu-2}{2N_\gamma}.$
	If $1<\mu\le2$, since $|A(z,w)|\le C\,d(z-w)^{1-\mu}$ on bounded sets, the estimate follows from Young's convolution inequality with the kernel $d(\cdot)^{1-\mu}\chi_{B_d(0,M+R_0)}\in L^a(\R^N)$, $\frac{\mu}{2N_\gamma}<\frac1a<\frac{\mu}{N_\gamma}$, which gives some $s>\frac{2N_\gamma}{\mu}$.
	If $\mu\le1$, the same estimate follows from H\"older's inequality, using $A(z,\cdot)\in L^{\infty}(B_d(0,R_0)).$
	
	Next, by H\"older's inequality, 
	\begin{align*}
		\int_{ B_d^c(0,R_0)}\frac{|v_i(w)|^{\2}}{d(z-w)^\mu}\dw &\leq \|v_i\|_{L^{2^*_\gamma}(\R^N)}^{\2}  \left( \int_{B_d^c(0,R_0)} \frac{1}{d(z-w)^{2N_\gamma}} \dw \right)^{\frac{\mu}{2N_\gamma}}.
	\end{align*}
	Since $z\in B_d(0,M)$ and $R_0$ is sufficiently large so that $R_0>M$, we have
	$d(z-w) \geq C(d(w)-M)$, for $w \in B_d^c(0,R_0)$. Hence
	\begin{align*}
		&\left(\int_{B_d(0,M)}\left(|\varphi(z)|^{\2}\int_{B_d^c(0,R_0)}\frac{|v_i(w)|^{\2}}{d(z-w)^\mu}\dw
		\right)^s \dz\right)^{1/s}\\
		&\le C_\varphi\left(\int_{B_d(0,M)}\left(\int_{B_d^c(0,R_0)}\frac{1}{(d(w) -M)^{2N_\gamma}}\dw
		\right)^{\frac{\mu s}{2N_\gamma}} \dz\right)^{1/s} \leq C_\varphi,
	\end{align*}
	where we have used the boundedness of ${v_i}$ in $L^{2^*_\gamma}(\mathbb R^N)$.
	Combining the above estimates with \eqref{2.15}, we obtain
	\[
	\left(\int_{B_d(0,M)}\left|\int_{\R^N}
	A(z,w)|v_i(w)|^{\2}\dw\right|^s \dz\right)^{1/s}
	\le C_\varphi .
	\]
	Now set $\alpha :=\frac{\mu s-2N_\gamma}
	{2N_\gamma+2N_\gamma s-\mu s}.$
	Then, by H\"older's inequality,
	\begin{align*}
		\int_{B_d(0,M)}|\Psi_i(z)|^{1+\alpha}\dz
		&\le\left(\int_{B_d(0,M)}\left|\int_{\R^N}A(z,w)|v_i(w)|^{\2}\dw\right|^s \dz\right)^{\frac{1+\alpha}{s}} \\
		& \quad\times
		\left(\int_{B_d(0,M)}|\varphi v_i|^{2_\gamma^*}\dz
		\right)^{\frac{(2N_\gamma-\mu)(1+\alpha)}{2N_\gamma}}\\ &\leq C_\varphi.
	\end{align*}
	Finally, we obtain \eqref{convergence} and hence $\int_{\R^N} \Psi_i(z) \dz \to 0$. We now apply the definition of the best constant $S_{H,L,\gamma}$. For every $\varphi \in C_0^\infty(\R^N)$, 
	\begin{align}
		S_{H,L,\gamma} \left(\int_{\R^N} \left(
		\int_{\R^N} \frac{|\varphi(w) v_i(w)|^{\2}}{d(z-w)^\mu}\dw\right)
		|\varphi(z) v_i(z)|^{\2}\dz\right)^{\frac{1}{\2}}
		\le \int_{\R^N}|\nabla_\gamma(\varphi v_i)|^2\dz.
		\label{2.13}
	\end{align}
	Now, we estimate the right-hand side.
	Using H\"older's inequality together with the boundedness of $\{v_i\}$ in $D^{1,2}_\gamma(\R^N)$, we obtain
	\begin{align*}
		\left| \int_{\R^N}|\nabla_\gamma(\varphi v_i)|^2\dz - \int_{\R^N} |\varphi|^2 |\nabla_\gamma v_i|^2\dz \right| \le C \int_{\R^N} |\nabla_\gamma \varphi|^2 | v_i|^2\dz  + C\left(\int_{\R^N}|\nabla_\gamma\varphi|^2|v_i|^2\dz\right)^{1/2}.
	\end{align*}
	Since $\varphi$ has compact support, the compact embedding
	$H^{1,2}_\gamma(\Omega)\hookrightarrow L^2(\Omega)$,
	where $\Omega$ is a bounded domain containing $\operatorname{supp}\varphi$,
	implies that the right-hand side tends to zero as $i\to\infty$.
	Passing to the limit in \eqref{2.13}, we obtain for all $\varphi \in C_0^\infty(\R^N)$
	\begin{equation*}
		S_{H,L,\gamma}\left(\int_{\R^N}|\varphi|^{2\2} \mathrm{d}\widetilde{\nu}\right)^{\frac{1}{\2}}\le \int_{\R^N}|\varphi|^2 \mathrm{d}\widetilde{\zeta}.
	\end{equation*}
	Applying Lemma \ref{lem2.4}, there exist an at most countable set $J$, distinct points $\{z_j\}_{j\in J}\subset\R^N$, and positive numbers $\{\nu_j\}_{j\in J}, \{\zeta_j\}_{j\in J}$ such that
	\begin{equation*}
		\widetilde{\nu}=\sum_{j\in J}\nu_j\delta_{z_j} \qquad \widetilde{\zeta} \ge \sum_{j\in J}\zeta_j\delta_{z_j} \quad \text{ with } \quad S_{H,L,\gamma}\nu_j^{\frac{1}{\2}}\leq \zeta_j,
		\qquad \forall j\in J.
	\end{equation*}
	Recalling the definitions of $\widetilde{\nu}$ and $\widetilde{\zeta}$, we obtain
	\begin{equation}\nonumber
		\nu=\left(\int_{\R^N}\frac{|u(w)|^{\2}}{d(z-w)^\mu}\dw\right)|u(z)|^{\2}\dz+\sum_{j\in J}\nu_j\delta_{z_j},
	\end{equation}
	and \begin{equation*}
		\zeta \geq |\nabla_\gamma u |^2 \dz + \sum_{j\in J}\zeta_j\delta_{z_j}, \quad \text{ with } S_{H,L,\gamma}\ \nu_j^{\frac{1}{\2}}\le\zeta_j,\qquad \forall j\in J.
	\end{equation*}
	Thus, \eqref{2.8}-\eqref{2.10} follow, and the proof is complete.
\end{proof}

\begin{proof}[The proof of Theorem \ref{thm1}] Let $\{u_i\}$ be a minimizing sequence for \eqref{1.12} as defined in \eqref{sequence}. Then, the vanishing case (i) in Lemma \ref{lem2.1} does not occur. The dichotomy case (iii) can also be excluded by Lemma \ref{lem2.2}. Therefore, by \eqref{2.5}, for every $\varepsilon>0$, there exist $R>0$ such that 
	\begin{equation}\nonumber
		\int_{B_d(0,R)} \rho_i(z) \dz \geq L -\varepsilon,
	\end{equation}
	for all sufficiently large $i$.
	For any $\widetilde R>R$, let $\varphi \in C_0^\infty(\R^N)$ satisfy $\varphi = 1$ in $B_d(0,\widetilde R)$ and $0 \leq \varphi \leq 1$. By the weak convergence of measures
	\[
	|\nabla_\gamma u_i|^2\dz \rightharpoonup \zeta
	\quad \text{and} \quad \left(\int_{\R^N}
	\frac{|u_i(w)|^{\2}}{d(z-w)^\mu}\dw\right)
	|u_i(z)|^{\2}\dz\rightharpoonup	\nu,
	\]
	we have
	\begin{align*}
		\int_{\R^N} \mathrm{d} \zeta + \int_{\R^N} \mathrm{d} \nu & \geq \int_{\R^N} \varphi(z) \mathrm{d} \zeta + \int_{\R^N} \varphi(z) \mathrm{d} \nu\\
		& = \lim_{i\to \infty} \int_{\R^N} \varphi(z) |\nabla_\gamma u_i|^2\dz +  \lim_{i\to \infty} \int_{\R^N} \varphi(z) \left(\int_{\R^N}
		\frac{|u_i(w)|^{\2}}{d(z-w)^\mu}\dw\right)
		|u_i(z)|^{\2}\dz\\
		& \geq \lim_{i\to \infty} \int_{B_d(0,\widetilde R)} |\nabla_\gamma u_i|^2\dz +  \lim_{i\to \infty} \int_{B_d(0, \widetilde R)} \left(\int_{\R^N}
		\frac{|u_i(w)|^{\2}}{d(z-w)^\mu}\dw\right)
		|u_i(z)|^{\2}\dz\\
		& \geq L -\varepsilon.
	\end{align*}
	Letting $\varepsilon \to 0$, we obtain $\int_{\R^N} \mathrm{d} \zeta + \int_{\R^N} \mathrm{d} \nu \geq L$. On the other hand, by the weak convergence of measures, we have $\int_{\R^N} \mathrm{d} \zeta + \int_{\R^N} \mathrm{d} \nu \leq 1+ S_{H,L,\gamma} = L$. Therefore,
	\[  
	\int_{\R^N} \mathrm{d} \zeta + \int_{\R^N} \mathrm{d} \nu=  L, \quad \int_{\R^N} \mathrm{d} \zeta = S_{H,L,\gamma}, \quad \text{ and } \int_{\R^N} \mathrm{d} \nu = 1. 
	\]
	Let us denote $\beta: = \int_{\R^N} \int_{\R^N} \frac{ |u(z)|^{\2} |u(w)|^{\2}}{d(z-w)^\mu} \dz \dw$.
	We claim that $\beta =1$. On the contrary, let us assume that $\beta <1$. Then, by Lemma \ref{lem2.5}
	\begin{align*}
		\sum_{j\in J} \nu_j = 1 - \beta, \quad \int_{\R^N} |\nabla_\gamma u|^2 \dz \leq S_{H,L,\gamma} - \sum_{j\in J} \zeta_j, \quad \text{ and } \zeta_j \geq S_{H,L,\gamma} \nu_j^{\frac{1}{\2}}.
	\end{align*}
	Therefore, we obtain
	\begin{align*}
		\int_{\R^N} |\nabla_\gamma u|^2 \dz \leq S_{H,L,\gamma}( 1 - \sum_{j\in J} \nu_j^{\frac{1}{\2}} ) < S_{H,L,\gamma} \,\beta^{\frac{1}{\2}}.
	\end{align*}
	On the other hand,
	\begin{align*}
		\int_{\R^N} |\nabla_\gamma u|^2 \dz & \geq \inf\left\{ \| \nabla_\gamma u\|^2_{L^2(\R^N)} : u\in \D, \int_{\R^N} \int_{\R^N} \frac{ |u(z)|^{\2} |u(w)|^{\2}}{d(z-w)^\mu} \dz \dw= \beta \right\} \\
		&= \beta^{\frac{1}{\2}} S_{H,L,\gamma}. 
	\end{align*}
	Hence, from the above two inequalities, the case $0<\beta<1$ is impossible. Therefore, we must have $\beta=0$, and thus $\nu = \delta_{\omega_0}, \zeta = S_{H,L,\gamma} \delta_{\omega_0}$ and $u=0$, for some $\omega_0 \in \R^N$.
	
	Next, we claim that $\omega_0 =(0, y_0)$, for some $y_0 \in \R^n$. We argue by contradiction, following a similar approach to that in \cite{Gandal}. Suppose that $\omega_0 = (x_0,y_0)$, where $x_0 \neq 0$. Then there exists $\widetilde{\delta}>0$ such that 
	$$B_{2\widetilde{\delta}}(\omega_0) \cap \{ x=0\} = \emptyset,$$
	where $B_{2\widetilde{\delta}}(\omega_0)$ denotes the Euclidean ball centered at $\omega_0$ with radius $2 \widetilde{\delta}$.
	Fix $0< \widehat{\delta} < \widetilde{\delta}$. 
	Since $B_{\widetilde\delta}(\omega_0)$ is away from the degeneracy set $\{x=0\}$, the Euclidean and Grushin gradients are equivalent on this ball. Moreover, by the Sobolev embedding
	\[
	H^1(B_{\widetilde\delta}(\omega_0)) \hookrightarrow
	L^{2^*}(B_{\widetilde\delta}(\omega_0)), \qquad
	2^*=\frac{2N}{N-2},
	\]
	and H\"older's inequality, we have 
	\begin{align*}
		\|u_i\|_{L^{2^*}(B_{\widehat\delta}(\omega_0))}^2
		&\leq
		\|u_i\|_{L^{2^*}(B_{\widetilde\delta}(\omega_0))}^2\\
		&\leq
		C\left(
		\|\nabla u_i\|_{L^2(B_{\widetilde\delta}(\omega_0))}^2
		+
		\|u_i\|_{L^2(B_{\widetilde\delta}(\omega_0))}^2
		\right)\\
		&\leq
		C\left(
		\|\nabla_\gamma u_i\|_{L^2(B_{\widetilde\delta}(\omega_0))}^2
		+
		|B_{\widetilde\delta}(\omega_0)|^{
			1-\frac{2}{2_\gamma^*}}
		\|u_i\|_{L^{2_\gamma^*}(B_{\widetilde\delta}(\omega_0))}^2
		\right)
		\leq C,
	\end{align*}
	where $C>0$ is independent of $i$ and $\widehat\delta$. Since $2_\gamma^*<2^*$,
	H\"older's inequality yields
	\[
	\|u_i\|_{L^{2_\gamma^*}(B_{\widehat\delta}(\omega_0))}^{\2}
	\leq
	|B_{\widehat\delta}(\omega_0)|^{
		\frac{\2(2^*-2_\gamma^*)}{2^*2_\gamma^*}}
	\|u_i\|_{L^{2^*}(B_{\widehat\delta}(\omega_0))}^{\2}.
	\]
	Therefore, by Proposition \ref{Hardy} and using the boundedness of $\{u_i\}$ in $L^{2^*_\gamma}(\R^N)$, we get,
	\begin{align*}
		&\int_{B_{\widehat\delta}(\omega_0)}
		\left(\int_{\mathbb R^N}
		\frac{|u_i(w)|^{\2}}{d(z-w)^\mu}\dw\right)
		|u_i(z)|^{\2}\dz\\
		&\qquad\leq
		C\|u_i\|_{L^{2_\gamma^*}(\mathbb R^N)}^{\2}
		\|u_i\|_{L^{2_\gamma^*}(B_{\widehat\delta}(\omega_0))}^{\2}\\
		&\qquad\leq
		C|B_{\widehat\delta}(\omega_0)|^{
			\frac{\2(2^*-2_\gamma^*)}{2^*2_\gamma^*}} \|u_i\|_{L^{2^*}(B_{\widehat\delta}(\omega_0))}^{\2} \le C |B_{\widehat\delta}(\omega_0)|^{
			\frac{\2(2^*-2_\gamma^*)}{2^*2_\gamma^*}},
	\end{align*}
	where $C>0$ is independent of $i$ and $\widehat\delta$.
	Choose
	$\varphi\in C_0^\infty(B_{\widehat\delta}(\omega_0))$ such that $0\leq\varphi\leq1$ and $\varphi \equiv 1$ in a neighborhood of $\omega_0$. Since $\nu = \delta_{\omega_0}$, by the weak convergence of measures,
	\begin{equation}\label{2.18}
		\lim_{i\to \infty} \int_{\mathbb R^N}\varphi(z)
		\left(\int_{\mathbb R^N}
		\frac{|u_i(w)|^{\2}}{d(z-w)^\mu}\dw\right)
		|u_i(z)|^{\2}\dz
		= \int_{\R^N} \varphi \text{d}\nu =1.
	\end{equation}
	On the other hand,
	\begin{align*}
		&\int_{\mathbb R^N}\varphi(z)
		\left(\int_{\mathbb R^N}
		\frac{|u_i(w)|^{\2}}{d(z-w)^\mu}\dw\right)
		|u_i(z)|^{\2}\dz \\
		&\le \int_{B_{\widehat\delta}(\omega_0)}
		\left(\int_{\mathbb R^N}
		\frac{|u_i(w)|^{\2}}{d(z-w)^\mu}\dw\right)
		|u_i(z)|^{\2}\dz \le C |B_{\widehat\delta}(\omega_0)|^{
			\frac{\2(2^*-2_\gamma^*)}{2^*2_\gamma^*}}.
	\end{align*}
	Here $C>0$ is independent of $i$ and $\widehat\delta$, we can choose $\widehat\delta>0$ sufficiently small so that the last
	quantity is less than $1/2$, which contradicts \eqref{2.18}. Hence, $x_0=0$ and $\omega_0=(0,y_0)$ for some $y_0\in\mathbb R^n$.
	Thus, by \eqref{2.0}, we have
	\[ 
	\frac{1}{2} = \sup_{\tilde y \in \R^n} \int_{B_d((0, \tilde y),1)} \rho_i \dz \geq \int_{B_d((0,y_0),1)} \rho_i \dz \to L \quad \text{as } i \to \infty, 
	\]
	which yields a contradiction. Therefore, $\beta = \int_{\R^N} \int_{\R^N} \frac{ |u(z)|^{\2} |u(w)|^{\2}}{d(z-w)^\mu} \dz \dw=1$ and so $\|\nabla_\gamma u\|^2_{L^2(\R^N)} = S_{H,L,\gamma}$.
	Hence, this completes the proof of Theorem \ref{thm1}.
\end{proof}

\section{Asymptotic behavior of extremals}
\label{sec3}
In this section, we establish the asymptotic estimates for nonnegative weak solutions of a general equation and then apply them to the critical Grushin-Choquard problem \eqref{1.1}. More precisely, we consider
\begin{equation}\label{3.1}
	\left\{
	\begin{aligned}
		-\Delta_\gamma u &= V(z)u &&\text{in }\mathbb R^N,\\
		u&\in\D,\quad u\geq0 &&\text{in }\mathbb R^N,
	\end{aligned}
	\right.
\end{equation}
where $0\leq V\in L^{\frac{N_\gamma}{2}}(\mathbb R^N)$. We first establish the local integrability and boundedness of solutions to \eqref{3.1} in Lemma \ref{lem3.1}, and then derive a preliminary pointwise decay estimate in Lemma \ref{lem3.2}. The local boundedness is obtained by adapting the classical Moser iteration scheme \cite{Moser} to the Grushin setting. The details are included for completeness.
\begin{lem}[Local integrability and boundedness]
	\label{lem3.1}
	Let $u$ be a nonnegative weak solution of \eqref{3.1} with $0\le V\in L^{\frac{N_\gamma}{2}}(\mathbb R^N).$ Then the following assertions hold.
	\begin{enumerate}
		\item[(i)] For every $0<r<\infty$, $u\in L^r_{\mathrm{loc}}(\mathbb R^N).$
		
		\item[(ii)] If $V\in L^t_{\mathrm{loc}}(\mathbb R^N)$ for some $t >\frac{N_\gamma}{2}.$ Then $u\in L^\infty_{\mathrm{loc}}(\mathbb R^N).$
		
	\end{enumerate}
\end{lem}
\begin{proof}
	Let $\Omega\subset \mathbb R^N$ be a bounded domain. For $q>1$ and $l>0$, define
	\[
	f(s)= \left\{
	\begin{aligned}
		&s^q,  \quad&& \text{ if } 0\le s\le l,\\
		&ql^{q-1}s-(q-1)l^q, \quad && \text{ if }  s \ge l,
	\end{aligned}
	\right.
	\]
	and 
	\[
	g(s)= f(s)[f'(s)] = \left\{
	\begin{aligned}
		&qs^{2q-1}, \quad && \text{ if }0\le s\le l,\\
		&ql^{2q-2}\big(qs-(q-1)l \big), \quad && \text{ if } s\ge l.
	\end{aligned}\right. 
	\]
	Observe that $g$ is piecewise $C^1$ with a single corner point at $s=l$, and
	\[
	g'(s)=\left\{
	\begin{aligned}
		&(2q-1)q^{-1}[f'(s)]^2, \quad && \text{if } 0\le s\le l,\\
		&[f'(s)]^2, \quad && \text{ if } s>l.
	\end{aligned} \right.
	\]
	In particular,
	\begin{equation}\label{3.2}
		g'(s)\ge [f'(s)]^2, \qquad \text{ and } \qquad 
		sg(s)\le q[f(s)]^2.
	\end{equation}
	Let $\eta\in C_0^\infty(\Omega)$ be a cutoff function to be specified later, and choose the test function $\varphi=\eta^2 g(u)$. Since $u$ is a weak solution of \eqref{3.1}, we obtain
	\[
	\int_\Omega \eta^2 g'(u)|\nabla_\gamma u|^2 \dz+ 2\int_\Omega \eta g(u) 
	\nabla_\gamma u \cdot\nabla_\gamma\eta \dz= \int_\Omega	V(z)u \eta^2 g(u)\dz.
	\]
	Using \eqref{3.2} and Young's inequality, we deduce that for every $\varepsilon\in(0,1)$,
	\begin{align*}
		\int_\Omega \eta^2[f'(u)]^2|\nabla_\gamma u|^2\dz &\le 2\int_\Omega \eta f(u) f'(u) |\nabla_\gamma u| |\nabla_\gamma\eta| \dz + \int_\Omega	V(z)u\eta^2 g(u)\dz \\
		&\le \varepsilon \int_\Omega \eta^2[f'(u)]^2|\nabla_\gamma u|^2\dz+ C_\varepsilon \int_\Omega
		[f(u)|\nabla_\gamma\eta|]^2\dz + q \int_\Omega V(z)[\eta f(u)]^2\dz.
	\end{align*}
	From the Grushin Sobolev inequality and choosing $\varepsilon=\frac12$ in the above inequality, we get
	\begin{align}\label{3.40}
		\left(\int_\Omega|\eta f(u)|^{2_\gamma^*}\dz
		\right)^{\frac{2}{2_\gamma^*}} 
		& \le C \int_\Omega \eta^2[f'(u)]^2|\nabla_\gamma u|^2\dz
		+ C \int_\Omega [f(u)|\nabla_\gamma\eta|]^2\dz \nonumber\\ 
		&\le C \int_\Omega
		[f(u)|\nabla_\gamma\eta|]^2\dz + C q \int_\Omega V(z)[\eta f(u)]^2\dz.
	\end{align}
	Applying H\"older's inequality together with $V\in L^{\frac{N_\gamma}{2}}(\Omega),$ we further obtain
	\[
	\left(\int_\Omega|\eta f(u)|^{2_\gamma^*}\dz
	\right)^{\frac{2}{2_\gamma^*}}\le C \int_\Omega
	[f(u)|\nabla_\gamma\eta|]^2\dz + Cq
	\|V\|_{L^{\frac{N_\gamma}{2}}(\Omega\cap\operatorname{supp}\eta)}\left(\int_\Omega|\eta f(u)|^{2_\gamma^*}\dz\right)^{\frac{2}{2_\gamma^*}}.\]
	 Since $V\in L^{\frac{N_\gamma}{2}}(\mathbb R^N)$,
	for every $z_0\in\Omega$, we may choose $R>0$ sufficiently small such that $B_d(z_0,2R)\subset \subset \Omega$ and $Cq \|V\|_{L^{\frac{N_\gamma}{2}}(B_d(z_0,2R))}
	< \frac12$.
	Taking $\operatorname{supp}\eta\subset B_d(z_0,2R)$, then we have
	\begin{equation}\nonumber
		\left(\int_\Omega|\eta f(u)|^{2_\gamma^*}\dz
		\right)^{\frac{2}{2_\gamma^*}}\le C
		\int_\Omega [f(u)|\nabla_\gamma\eta|]^2 \dz.
	\end{equation}
	Passing to the limit as $l \to\infty$, we conclude that
	\begin{equation}\label{3.5}
		\left(\int_\Omega\eta^{2_\gamma^*}u^{q2_\gamma^*}\dz\right)^{\frac{2}{2_\gamma^*}}\le C\int_\Omega
		|\nabla_\gamma\eta|^2 u^{2q}\dz,
	\end{equation}
	for every $q>1$. Let $R\le \overline R< R'<2R$, and choose $\eta$ such that $\eta\equiv1$ in $B_d(z_0,\overline R )$,
	$\eta\equiv0$ in $B_d^c(z_0,R'),$ $0\le\eta\le1,$ and $|\nabla_\gamma\eta| \le \frac{C}{R'-\overline R}$.
	Then \eqref{3.5} implies
	\[
	\left(\int_{B_d(z_0,\overline R)} u^{q2_\gamma^*}\dz\right)^{\frac1{q2_\gamma^*}}\le \left(\frac{C}{R'-\overline R} \right)^{\frac1q} \left(\int_{B_d(z_0,R')}
	u^{2q}\dz\right)^{\frac1{2q}}.
	\]
	Define $\chi=\frac{2_\gamma^*}{2}=\frac{N_\gamma}{N_\gamma-2},$ and let $r_j =R+\frac{2R}{2^j},$ for $j=1,2,\dots.$ Choosing $R'=r_j, \overline R =r_{j+1},$ and $q=\chi^j,$  we obtain
	\[
	\|u\|_{L^{2\chi^{j+1}}(B_d(z_0,r_{j+1}))}
	\le \left( \frac{C2^j}{R} \right)^{\frac1{\chi^j}}
	\|u\|_{L^{2\chi^j}(B_d(z_0,r_j))}.
	\]
	Iterating the above inequality yields
	\begin{align*}
		\|u\|_{L^{2\chi^{j+1}}(B_d(z_0,r_{j+1}))}\le 
		2^{\frac{j}{\chi^j}}\left( \frac{C}{R} \right)^{\frac1{\chi^j}} \|u\|_{L^{2\chi^j}(B_d(z_0,r_j))}
		\leq 2^{\sum_{k=1}^j \frac{k}{\chi^k}}\left( \frac{C}{R} \right)^{\sum_{k=1}^{j}\frac1{\chi^k}} \|u\|_{L^{2_\gamma^*}(B_d(z_0, 2R))}.
	\end{align*}
	By simple computation, we can see that $\sum_{k=1}^\infty \frac{1}{\chi^k} = \frac{N_\gamma-2}{2}$ and $\sum_{k=1}^\infty \frac{k}{\chi^k} <\infty$. We may choose $j$ sufficiently large (depending on $r$) so that $ r \leq 2 \chi^{j+1}$. Hence, for every 
	$r\ge 2_\gamma^*$, we have
	\[
	\|u\|_{L^r(B_d(z_0,R))} \le C  R^{-\frac{N_\gamma-2}{2}} \|u\|_{L^{2_\gamma^*}(B_d(z_0,2R))} \le C  R^{-\frac{N_\gamma-2}{2}} \|u\|_{L^{2_\gamma^*}(\mathbb R^N)}, \quad \text{ for all } z_0 \in \Omega.
	\]
	By a finite covering argument, we conclude that
	\[ \|u\|_{L^r(\Omega)} \leq C(|\Omega|) \|u\|_{L^{2_\gamma^*}(\R^N)}, \quad \forall \ \Omega \subset \subset \R^N. \]
	Therefore, $u\in L^r_{\mathrm{loc}}(\mathbb R^N)$ for every $0<r<\infty$. 
	
	Next, we assume that $V\in L^t_{\mathrm{loc}}(\mathbb R^N)$ for some  $t>\frac{N_\gamma}{2}.$ Arguing exactly as above, by H\"older's inequality we obtain
	\[
	\int_\Omega V(z)[\eta f(u)]^2\dz \le \|V\|_{L^t(\Omega)}
	\|\eta f(u)\|_{L^{2t'}(\Omega)}^2,
	\]
	where $t'=\frac{t}{t-1}$. Since $2< 2t'<2_\gamma^*$, interpolation inequality and the Grushin Sobolev inequality implies that
	\begin{equation}
		\label{3.70}
		\|\eta f(u)\|_{L^{2t'}(\Omega)} \le\bar \varepsilon
		\|\eta f(u)\|_{L^{2_\gamma^*}(\Omega)} +
		C\bar\varepsilon^{-\frac{N_\gamma}{2t-N_\gamma}}
		\|\eta f(u)\|_{L^2(\Omega)},
	\end{equation}
	for every $\bar \varepsilon>0$. 
	Combining \eqref{3.40} with \eqref{3.70}, we can deduce
	\begin{align*}
		\|\eta f(u)\|_{L^{2_\gamma^*}(\Omega)}^2
		&\le C\int_\Omega [f(u)]^2|\nabla_\gamma\eta|^2\dz +
		Cq \|V\|_{L^t(\Omega)} \Big[ \bar\varepsilon^2
		\|\eta f(u)\|_{L^{2_\gamma^*}(\Omega)}^2 
		+ C \bar\varepsilon^{-\frac{2N_\gamma}{2t-N_\gamma}}
		\|\eta f(u)\|_{L^2(\Omega)}^2\Big].
	\end{align*}
	Choosing $\bar \varepsilon^2 = (2Cq\|V\|_{L^t(\Omega)})^{-1}$, we have
	\[
	\|\eta f(u)\|_{L^{2_\gamma^*}(\Omega)}^2
	\le C\int_\Omega
	[f(u)]^2|\nabla_\gamma\eta|^2\dz +
	Cq^{\frac{2t}{2t-N_\gamma}}
	\|V\|_{L^t(\Omega)}^{\frac{2t}{2t-N_\gamma}}
	\|\eta f(u)\|_{L^2(\Omega)}^2.
	\]
	Since $q >1$ and $t>\frac{N_\gamma}{2}$, we conclude that
	\begin{align*}
		\|\eta f(u)\|_{L^{2_\gamma^*}(\Omega)}^2\le
		Cq^{\frac{2t}{2t-N_\gamma}} \int_\Omega [f(u)]^2
		\bigl(|\nabla_\gamma\eta|^2+\eta^2\bigr)\dz,
	\end{align*}
	where the constant $C>0$ depends only on $N_\gamma$, $t$, and
	$\|V\|_{L^t(\Omega)}$, but is independent of $q$.
	Passing to the limit as $l\to\infty$, we deduce
	\[
	\left( \int_\Omega \eta^{2_\gamma^*}u^{q2_\gamma^*}\dz
	\right)^{\frac{1}{q2_\gamma^*}} \le (Cq)^{\frac{t}{q(2t-N_\gamma)}}
	\left(
	\int_\Omega
	u^{2q}\big(|\nabla_\gamma\eta|^2+\eta^2\big)\dz
	\right)^{\frac1{2q}}.
	\]
	Now performing the same Moser iteration as above with $\chi=\frac{2_\gamma^*}{2}=\frac{N_\gamma}{N_\gamma-2}$ and $r_j=R+\frac{2R}{2^j}$. Choosing $R'=r_j$, $\overline{R}=r_{j+1}$, and $q=\chi^j$, we obtain
	\[
	\|u\|_{L^{2\chi^{j+1}}(B_d(z_0,r_{j+1}))}
	\le
	(C\chi^{j})^{\frac{t}{\chi^j(2t-N_\gamma)}}
	\left(\frac{C2^j}{R}\right)^{\frac1{\chi^j}}
	\|u\|_{L^{2\chi^j}(B_d(z_0,r_j))}.
	\]
	Iterating the above inequality and using $\sum_{j=1}^\infty \frac{j}{\chi^j}<\infty$ and $\sum_{j=1}^\infty \frac1{\chi^j}<\infty$, we conclude that
	$\sup_j
	\|u\|_{L^{2\chi^j}(B_d(z_0,r_j))}<\infty.$ Since $2\chi^j\to\infty$ and $B_d(z_0,R) \subset B_d(z_0,r_j)$, it follows that $u\in L^\infty(B_d(z_0,R)).$
	Since $z_0\in\Omega$ and $R>0$ are arbitrary, $u\in L^\infty_{\mathrm{loc}}(\mathbb R^N).$
	The proof is complete.
	\end{proof}
	
	We next establish a first quantitative estimate on the decay of weak solutions at infinity. Although the estimate obtained below is not optimal, it provides the starting point for deriving the sharp asymptotic behavior of solutions to \eqref{1.1}.
	\begin{lem}[Preliminary decay estimate]
	\label{lem3.2}
	Let $u$ be a nonnegative weak solution of \eqref{3.1} with $0\le V\in L^{\frac{N_\gamma}{2}}(\mathbb R^N).$
	Then there exist constants $\sigma>0$ and $\widehat r\ge 2_\gamma^*$ such that, for every $\overline{r}\ge \widehat r$, one can find $R_0>1$ satisfying
	\begin{equation}\label{3.6}
		\|u\|_{L^{\overline{r}}(B_d^c(0,2R))} \le
		C R^{-\frac{N_\gamma-2}{2}-\frac{\sigma}{2}}
		\qquad \text{for all } R>R_0,
	\end{equation}
	where the constant $C>0$ is independent of $\overline{r}$ and $R$.
	Assume furthermore that there exist $q>\frac{N_\gamma}{2}$
	and $\widetilde R>1$ such that
	\begin{equation}\label{3.7}
		\|V\|_{L^q(B_d(z,1))}\le C
		\qquad \text{for all } d(z)>2\widetilde R,
	\end{equation}
	where the constant $C>0$ is independent of $z$. If \eqref{3.6} holds for sufficiently large $\overline{r}$, then there exists a constant $C>0$ such that
	\begin{equation}\label{3.8}
		u(z)\le \frac{C}{1+d(z)^{\frac{N_\gamma-2}{2}+\frac{\sigma}{2}}}
		\qquad \text{in } \mathbb R^N.
	\end{equation}
	\end{lem}
	
	\begin{proof}
	Let $R_0>1$ be sufficiently large to be fixed later, and let $q>1$. For $R>R_1>R_0$, choose a cutoff function $\xi\in C_0^\infty(\mathbb R^N)$ such that $\xi\equiv0$ in $B_d(0,R_1)$,
	$\xi\equiv1$ in $B_d^c(0,R), 0\le\xi\le1,|\nabla_\gamma \xi| \le \frac{C}{R-R_1}.$ Define $\eta=\xi^2 u^{2q-1}.$
	Using $\eta$ as a test function in \eqref{3.1}, we obtain
	\[
	\int_{\mathbb R^N} \nabla_\gamma u \cdot \nabla_\gamma \eta \dz =\int_{\mathbb R^N} V(z)u\eta \dz.
	\]
	We first estimate the right-hand side. By H\"older's inequality, we can get
	\begin{align} \label{3.9}
		\int_{\mathbb R^N} V(z)u\eta \dz & =\int_{B_d^c(0,R_0)} V(z) \xi^2 u^{2q} \dz \le
		\|V\|_{L^{\frac{N_\gamma}{2}}(B_d^c(0,R_0))}\left(
		\int_{B_d^c(0,R_0)} |\xi u^q|^{2_\gamma^*}\dz
		\right)^{\frac{2}{2_\gamma^*}}.
	\end{align}
	On the other hand, by Young's inequality, for any $\varepsilon>0$
	\begin{align} 
		\int_{\mathbb R^N} \nabla_\gamma u \cdot \nabla_\gamma \eta \dz & = (2q-1)\int_{B_d^c(0,R_0)}\xi^2 u^{2q-2} |\nabla_\gamma u|^2 \dz + 2 \int_{B_d^c(0,R_0)}
		\xi u^{2q-1} \nabla_\gamma u \cdot \nabla_\gamma\xi\dz \nonumber \\
		& \geq (2q-1-\varepsilon)\int_{B_d^c(0,R_0)}\xi^2 u^{2q-2} |\nabla_\gamma u|^2 \dz
		- C_\varepsilon \int_{B_d^c(0,R_0)} u^{2q} |\nabla_\gamma\xi|^2\dz . \nonumber
	\end{align}
	Choosing $\varepsilon>0$ sufficiently small, we deduce that
	\begin{align}\label{3.11}
		\int_{\mathbb R^N}
		\nabla_\gamma u \cdot \nabla_\gamma \eta \dz \geq \frac{C_1}{q} \int_{B_d^c(0,R_0)}|\nabla_\gamma(\xi u^q)|^2\dz - C_2 \int_{B_d^c(0,R_0)} u^{2q} |\nabla_\gamma\xi|^2 \dz,
	\end{align} 
	for some $C_1, C_2 >0$ independent of $q$. From \eqref{3.9} and \eqref{3.11} together with the Grushin Sobolev inequality, we further obtain	
	\begin{align} \nonumber
		\frac{C_3}{q}\left(\int_{B_d^c(0,R_0)}|\xi u^q|^{2_\gamma^*}\dz\right)^{\frac{2}{2_\gamma^*}}-C_2\int_{B_d^c(0,R_0)} u^{2q} |\nabla_\gamma\xi|^2 \dz\le
		\|V\|_{L^{\frac{N_\gamma}{2}}(B_d^c(0,R_0))}\left(\int_{B_d^c(0,R_0)} |\xi u^q|^{2_\gamma^*}\dz\right)^{\frac{2}{2_\gamma^*}}.
	\end{align}	
	Since $V\in L^{\frac{N_\gamma}{2}}(\mathbb R^N),$
	we may choose $R_0$ sufficiently large so that
	\[
	\|V\|_{L^{\frac{N_\gamma}{2}}(B_d^c(0,R_0))}\le
	\frac{C_3}{2q}.
	\]
	Then, it follows that
	\begin{equation} \label{3.12}
		\left(\int_{B_d^c(0,R_0)}|\xi u^q|^{2_\gamma^*}\dz
		\right)^{\frac{2}{2_\gamma^*}}\le Cq
		\int_{B_d^c(0,R_0)} u^{2q} |\nabla_\gamma\xi|^2 \dz.
	\end{equation}
	Recalling the properties of $\xi$, we have
	\[
	\left( \int_{B_d^c(0,R)} u^{q2_\gamma^*}\dz \right)^{\frac1{q2_\gamma^*}}\le Cq^{\frac{1}{2q}}
	\left(\frac1{R-R_1} \right)^{\frac1q}\left(
	\int_{B_d^c(0,R_1)} u^{2q}\dz\right)^{\frac1{2q}},
	\]
	for every $R>R_1>R_0$.
	
	Set $\chi=\frac{2_\gamma^*}{2}=\frac{N_\gamma}{N_\gamma-2}> 1.$ For $R>R_0$, define the sequence $r_j=2R-\frac{2R}{2^j},
	j=1,2,\dots$. Taking
	$R=r_{j+1}, R_1=r_j, q=\chi^j$, we obtain
	\begin{align*}
		\left(\int_{B_d^c(0,r_{j+1})} u^{2\chi^{j+1}}\dz\right)^{\frac1{2\chi^{j+1}}}
		&\le C(\chi^j)^{\frac{1}{2\chi^j}}\left(\frac{1}{r_{j+1}-r_j}
		\right)^{\frac1{\chi^j}}\left(\int_{B_d^c(0,r_j)}u^{2\chi^j} \dz\right)^{\frac1{2\chi^j}}\\
		& \le C \chi^{\frac{j}{2\chi^j}}\left(\frac{2^j}{R}
		\right)^{\frac1{\chi^j}}\left(\int_{B_d^c(0,r_j)}
		u^{2\chi^j}\dz \right)^{\frac1{2\chi^j}}.
	\end{align*}
	Iterating the above, we arrive at
	\begin{align*}
		\left(\int_{B_d^c(0,r_{j+1})} u^{2\chi^{j+1}}\dz
		\right)^{\frac1{2\chi^{j+1}}}
		&\le C \prod_{k=1}^j
		\left[\chi^{\frac{k}{2\chi^k}}\left(\frac{2^k}{R}
		\right)^{\frac1{\chi^k}}\right]\left(
		\int_{B_d^c(0,R)}u^{2_\gamma^*}\dz\right)^{\frac1{2_\gamma^*}}\\
		& \le C \left(
		2\chi^{\frac{1}{2}} \right)^{\sum_{k=1}^j \frac{k}{\chi^k}}R^{-\sum_{k=1}^j \frac1{\chi^k}}
		\left(\int_{B_d^c(0,R)}
		u^{2_\gamma^*}\dz\right)^{\frac1{2_\gamma^*}}.
	\end{align*}
	Now observe that
	\[
	\sum_{k=1}^\infty \frac{k}{\chi^k}<\infty, \quad \text{ and } \quad \sum_{k=1}^\infty \frac1{\chi^k}=\frac{N_\gamma-2}{2}.
	\]
	For every $\overline{r}  >2_\gamma^*$, there exists $R_0>0$, depending on $\overline{r}$, such that
	\begin{equation}\label{3.14}
		\|u\|_{L^{\overline{r}}(B_d^c(0,2R))}\le \frac{C}{R^{\frac{N_\gamma-2}{2}-o_{\overline{r}}(1)}}
		\|u\|_{L^{2_\gamma^*}(B_d^c(0,R))}\qquad \forall R>R_0,
	\end{equation}
	where $o_{\overline{r}}(1)\to0$ as $\overline{r} \to\infty.$
	
	It remains to estimate $\|u\|_{L^{2_\gamma^*}(B_d^c(0,R))}$.
	Choose a cutoff function $\xi$ satisfying
	$\xi\equiv0$ in $B_d(0,R)$, $\xi\equiv1$ in $B_d^c(0,2R)$,
	$0\le\xi\le1, |\nabla_\gamma\xi|\le \frac{C}{R},$
	and take $\eta=\xi^2 u.$ Repeating the argument leading to \eqref{3.12}, we obtain
	\begin{align}
		\left(\int_{\mathbb R^N} |\xi u|^{2_\gamma^*}\dz
		\right)^{\frac1{2_\gamma^*}}
		\le C\left(\int_{\mathbb R^N}
		|\nabla_\gamma\xi|^2 u^2\dz\right)^{\frac12} \leq C\left(\frac1{R^2}
		\int_{B_d(0, 2R)\setminus B_d(0, R)}u^2 \dz\right)^{\frac12}. \nonumber
	\end{align}
	Applying H\"older's inequality and using $|B_d(0,2R)\setminus B_d(0,R)|\le CR^{N_\gamma},$
	we obtain 
	\begin{align*}
		\left(\int_{\mathbb R^N}|\xi u|^{2_\gamma^*}\dz
		\right)^{\frac1{2_\gamma^*}}\le C\left(
		\int_{B_d(0,2R)\setminus B_d(0,R)} u^{2_\gamma^*}\dz
		\right)^{\frac1{2_\gamma^*}}.
	\end{align*}
	Therefore,
	\begin{align*} 
		\int_{B_d^c(0,2R)}u^{2_\gamma^*}\dz
		\le\int_{\mathbb R^N} |\xi u|^{2_\gamma^*}\dz 
		\le C \int_{B_d(0,2R)\setminus B_d(0,R)}
		u^{2_\gamma^*}\dz=C
		\int_{B_d^c(0,R)} u^{2_\gamma^*}\dz -C \int_{B_d^c(0,2R)}
		u^{2_\gamma^*}\dz.
	\end{align*}
	That is,
	\begin{equation}\nonumber
		\int_{B_d^c(0,2R)} u^{2_\gamma^*}\dz\le \frac{C}{C+1}
		\int_{B_d^c(0,R)} u^{2_\gamma^*}\dz.
	\end{equation}
	Set
	\[
	\theta:=\left(\frac{C}{C+1}\right)^{1/2_\gamma^*}\in(0,1),
	\qquad \text{ and } \qquad
	\Phi(R):=\|u\|_{L^{2_\gamma^*}(B_d^c(0,R))}.
	\]
	Thus,
	\[
	\Phi(2R)\leq\theta\Phi(R),\qquad R\geq R_0.
	\]
	Iterating this inequality gives
	\begin{equation}\nonumber
		\Phi(2^jR_0)\leq\theta^j\Phi(R_0),
		\qquad j\in\mathbb N.
	\end{equation}
	For $d(z)\geq 2R_0$, choose $j\geq 1$ such that
	$2^jR_0\leq d(z)<2^{j+1}R_0.$
	Since $\Phi$ is nonincreasing, it follows that
	\[
	\Phi(d(z))
	\leq \Phi(2^jR_0)
	\leq \theta^j\Phi(R_0).
	\]
	Moreover, $j\geq \log_2\left(\frac{d(z)}{2R_0}\right)$, therefore with $\sigma:=\log_2\frac1\theta>0,$
	we obtain
	\begin{equation}\label{3.16a}
		\Phi(d(z))\leq \frac{C}{d(z)^\sigma},
		\qquad d(z)\geq 2R_0.
	\end{equation}
	Combining \eqref{3.14} with \eqref{3.16a}, we obtain, for every fixed
	$\overline{r}>2_\gamma^*$ and all sufficiently large $R$,
	\[
	\|u\|_{L^{\overline{r}}(B_d^c(0,2R))}
	\le
	C R^{-\frac{N_\gamma-2}{2}-\sigma+o_{\overline{r}}(1)}.
	\]
	Choose $\widehat r>2_\gamma^*$ sufficiently large so that
	$o_{\widehat r}(1)<\sigma/2$. Then, for any
	$\overline{r}\geq\widehat r$,
	\begin{equation}\label{3.17}
		\|u\|_{L^{\overline{r}}(B_d^c(0,2R))}
		\leq
		\frac{C}{R^{\frac{N_\gamma-2}{2}+\frac{\sigma}{2}}},
		\qquad \overline{r} \geq\widehat r,\quad R\geq R_0.
	\end{equation}
	where the constant $C>0$ is independent of $R$. This proves the decay property stated in \eqref{3.6}.
	
	Next, assume that the uniform boundedness condition \eqref{3.7} holds, namely,
	\[
	\|V\|_{L^q(B_d(z,1))} \le C \qquad
	\text{for all } d(z)>2\widetilde R,
	\]
	for some
	$q>\frac{N_\gamma}{2}.$ Fix $z\in\mathbb R^N$ such that $d(z)=4R$ and  $R>\max\{R_0,\widetilde R\} >1$. Applying the local boundedness estimate for degenerate elliptic equations on $B_d(z,1)$, which follows by the same argument as in the uniformly elliptic case (see \cite{Han}), together with \eqref{3.17}, yields
	\[
	|u(z)|\le \sup_{B_d(z,1/2)} |u(w)| \le \widetilde C
	\|u\|_{L^{\overline{r}}(B_d(z,1))},
	\]
	for every fixed $\overline{r} \ge\widehat r$. Since $B_d(z,1) \subset B_d^c(0,2R)$, we conclude that
	\[
	|u(z)| \le \widetilde C \|u\|_{L^{\overline{r}}(B_d^c(0,2R))}
	\le \frac{C}{R^{\frac{N_\gamma-2}{2}+\frac{\sigma}{2}}}.
	\]
	Combining this estimate with Lemma \ref{lem3.1}, this proves the pointwise decay \eqref{3.8}.
	\end{proof}
	
	Next, we prove that some special functions are supersolutions.
	\begin{lem}\label{lem3.3}
	Let $C_V>0$ and $\beta>2$. Then there exist constants
	$0<\delta<1, 0<\varepsilon<\beta-2, R_1=R_1(N_\gamma,C_V,\beta)>1,$
	such that the function
	\[
	v(z)= d(z)^{2-N_\gamma} \left(1-\delta e^{\frac{\varepsilon|x|^2}{6d(z)^2}} d(z)^{-\varepsilon}
	\right) \in D^{1,2}_\gamma(B_d^c(0,R_1))
	\]
	is a supersolution of
	\[
	-\Delta_\gamma v=W(z)v, \qquad z\in B_d^c(0,R_1),
	\]
	where $W$ is a positive function satisfying
	$W\in L^{\frac{N_\gamma}{2}}(B_d^c(0,R_1))$
	and
	\[
	W(z)\ge C_Vd(z)^{-\beta}, \qquad z\in B_d^c(0,R_1).
	\]
	\end{lem}
	
	\begin{proof}
	Set
	\[
	F(z)=\frac{|x|^2}{d(z)^2}, \qquad \text{ and } \quad
	\widetilde v(z)=e^{\frac{\varepsilon}{6}F(z)}
	d(z)^{2-N_\gamma-\varepsilon}.
	\]
	Then
	\[
	-\Delta_\gamma v=\delta \Delta_\gamma\widetilde v, \quad \text{ with } v=d^{2-N_\gamma}-\delta\widetilde v.
	\]
	A direct computation (see Appendix \ref{app1}) yields
	\begin{equation} \label{3.19}
		-\Delta_\gamma v= \delta e^{\frac{\varepsilon}{6}F(z)}
		d(z)^{-N_\gamma-\varepsilon} h\left(\frac{|x|}{d(z)}\right),
	\end{equation}
	where
	\[
	\begin{aligned}
		h(t)=
		\varepsilon(N_\gamma-2+\varepsilon)t^{2\gamma}
		+\frac{m\varepsilon}{3}-\frac{N_\gamma\varepsilon}{3}t^{2\gamma+2} +\frac{\varepsilon^2}{9} \left(t^2-t^{2\gamma+4} \right), \qquad 0\le t\le1.
	\end{aligned}
	\]
	Since $t^{2\gamma+2}\le t^{2\gamma}, t^2-t^{2\gamma+4}\ge0,$
	we obtain
	\[
	\begin{aligned}
		h(t) \ge \varepsilon \left[ \left(
		N_\gamma-2+\varepsilon-\frac{N_\gamma}{3}
		\right)t^{2\gamma}+\frac{m}{3}\right] =
		\varepsilon\left[\left(\frac{2N_\gamma}{3}-2+\varepsilon\right)t^{2\gamma}+\frac{m}{3}\right].
	\end{aligned}
	\]
	Since $N_\gamma>3$, therefore
	$h(t)\ge m\varepsilon/3$ for $0\le t\le1$ and
	\[
	-\Delta_\gamma v\ge\frac{m\delta\varepsilon}{3}
	e^{\frac{\varepsilon}{6}F(z)} d(z)^{-N_\gamma-\varepsilon}.
	\]
	Choosing $R_1$ sufficiently large so that
	$$\delta e^{\frac{\varepsilon}{6}F(z)}R_1^{-\varepsilon} \leq \delta e^{\frac{\varepsilon}{6}}R_1^{-\varepsilon}
	\le\frac12,$$
	we have $\frac12d^{2-N_\gamma}\le v \le d^{2-N_\gamma}$ in $B_d^c(0,R_1).$
	Therefore, $W(z):= -\Delta_\gamma v(z)/v(z)$
	is well defined and positive in $B_d^c(0,R_1)$. Moreover,
	\[
	W(z) \ge \frac{m\delta\varepsilon}{3} d(z)^{-2-\varepsilon}.
	\]
	Finally, choosing $\varepsilon=\frac{\beta-2}{2},$
	we have
	\[
	d(z)^{-2-\varepsilon} = d(z)^{\frac{\beta-2}{2}} d(z)^{-\beta}
	\ge R_1^{\frac{\beta-2}{2}} d(z)^{-\beta},
	\]
	for every $z\in B_d^c(0,R_1)$. Taking $R_1$ large enough, if necessary, we may assume that
	$\frac{m\delta\varepsilon}{3} R_1^{\frac{\beta-2}{2}}\ge C_V,$
	which yields
	\[
	W(z)\ge C_Vd(z)^{-\beta}, \qquad z\in B_d^c(0,R_1).
	\]
	Finally, since $W(z)\le Cd(z)^{-2-\varepsilon},$
	we conclude that $W \in L^{\frac{N_\gamma}{2}}(B_d^c(0,R_1))$. This completes the proof.
	\end{proof}
	The following theorem is the comparison principle for the subsolution and supersolution of \eqref{3.1} in the exterior domain, the proof is given in \cite{Gandal} for the Grushin operator and in \cite{Xiang} for the $p$-Laplace operator.
	
	\begin{lem} \label{lem3.4}
	Let $\Omega$ be an exterior domain such that $\Omega^c$ is bounded and $V \in L^{\frac{N_\gamma}{2}} (\Omega)$. Let $u \in D^{1,2}_\gamma(\Omega)$ be a subsolution of equation \eqref{3.1} and $v \in D^{1,2}_\gamma(\Omega)$ be a positive supersolution of 
	\begin{equation*}
		-\Delta_\gamma v = W v \quad \text{ in } \quad \Omega,
	\end{equation*}
	such that $\inf_{\partial \Omega} v >0$, where function $W \in L^{\frac{N_\gamma}{2}}$ and $V\le W$ in $\Omega$. Moreover, assume that
	\begin{equation*}
		\limsup_{R \to \infty} \frac{1}{R} \int_{B_d(0,2R) \setminus B_d(0,R)} u^2 |\nabla_\gamma \log v| \dz = 0.
	\end{equation*}
	If $u \le v$ on $\partial \Omega$, then $u \le v$ in $\Omega$.
	\end{lem}
	
	We are now in a position to establish the sharp asymptotic behavior of any positive weak solution $u$ of \eqref{3.1}. The proof of the asymptotic estimates in Theorem \ref{thm1.2} will be carried out through two steps. We first prove the existence of a positive constant $C_0>0$ such that
	\begin{equation}\label{3.18}
	u(z)\le
	\frac{C_0}{1+d(z)^{N_\gamma-2}}
	\qquad \text{in } \mathbb{R}^N.
	\end{equation}
	To establish \eqref{3.18}, we shall make use of the following results.
	
	\begin{lem}
	\label{lem3.5}
	Let $\Omega$ be an exterior domain in $\mathbb{R}^N$ such that $\Omega^c$ is bounded, and let $V \in L^{\frac{N_\gamma}{2}}(\Omega)$ satisfy
	$V(z)\le C_V d(z)^{-\beta}$ in $\Omega,$
	for some constants $C_V>0$ and $2<\beta$. Suppose that
	$u\in D^{1,2}_\gamma(\Omega)$ is a weak subsolution of
	\[
	-\Delta_{\gamma} u = V(z)u
	\qquad \text{in } \Omega.
	\]
	Then there exists a constant $C=C(N_\gamma,\beta,C_V)>0$
	such that
	\[
	u(z)\le C M d(z)^{2-N_\gamma}
	\qquad \text{in } B_d^c(0, R_1),
	\]
	where
	$M=\sup_{\partial B_d(0,R_1)}u^+,$
	and $R_1>1$ depends only on $N_\gamma,C_V$, and $\beta$.
	\end{lem}
	\begin{proof}
	Let $u\in D^{1,2}_\gamma(\Omega)$ be a subsolution of
	\eqref{3.1} satisfying
	\[
	V(z)\le C_V d(z)^{-\beta} \qquad\text{in }B_d^c(0,R_1),
	\]
	for some $\beta>2$. By Lemma \ref{lem3.3}, there exists a positive supersolution $v(z) =  d(z)^{2-N_\gamma} \left(1-\delta e^{\frac{\varepsilon|x|^2}{6d(z)^2}} d(z)^{-\varepsilon}
	\right) $ of
	\[
	-\Delta_\gamma v= W(z)v \quad\text{in }B_d^c(0,R_1),
	\]
	where $W \in L^{N_\gamma/2}(B_d^c(0,R_1))$ and$W(z)\ge C_Vd(z)^{-\beta}\ge V(z).$ Let $k>0$ and define
	\[
	\widehat v=C(M+k)v, \qquad
	C=\left(\inf_{\partial B_d(0,R_1)}v\right)^{-1}, \qquad
	M=\sup_{\partial B_d(0,R_1)}u^+.
	\]
	Then $\widehat v$ is a positive supersolution of
	\[
	-\Delta_\gamma w= W(z)w \quad\text{in }B_d^c(0,R_1),
	\]
	and $\inf_{\partial B_d(0,R_1)}\widehat v=M+k.$
	Hence $u\le\widehat v \qquad\text{on }\partial B_d(0,R_1).$
	To verify the decay condition required by the comparison principle, we use
	\[
	|\nabla_\gamma \log v(z)|\le \frac{C}{d(z)},
	\]
	for $d(z)$ sufficiently large. Therefore,
	\begin{align*}
		\frac{1}{R} \int_{B_d(0,2R)\setminus B_d(0,R)}
		u^2|\nabla_\gamma\log v|\dz
		&\le \frac{C}{R^2} \int_{B_d(0,2R)\setminus B_d(0,R)}u^2\dz\\
		&\le C\left( \int_{B_d(0,2R)\setminus B_d(0,R)}
		|u|^{2_\gamma^*}\dz
		\right)^{\frac{2}{2_\gamma^*}},
	\end{align*}
	where $C$ is independent of $R$. Since
	$u\in L^{2_\gamma^*}(\mathbb R^N)$, the right-hand side tends to zero as $R\to\infty$. Hence, the required decay condition is satisfied.
	
	We may therefore apply the Lemma \ref{lem3.4} to the subsolution $u$ and the supersolution $\widehat v$ in $B_d^c(0,R_1)$ to obtain
	\[
	u(z)\le \widehat v(z) \le C(M+k)d(z)^{2-N_\gamma},
	\qquad z\in B_d^c(0,R_1),
	\]
	where $M=\sup_{\partial B_d(0,R_1)}u^+$
	and $C$ is independent of $k$. Letting $k\to0$ yields
	\[
	u(z)\le C M d(z)^{2-N_\gamma},
	\qquad z\in B_d^c(0,R_1).
	\]
	This completes the proof.
	\end{proof}
	Our next step is to prove the lower bound estimate of a positive solution.
	\begin{lem}
		\label{lem3.6}
		Let $\Omega$ be an exterior domain in $\R^N$ and $u$ be a positive weak solution of
		\[
		-\Delta_{\gamma} u \ge 0 \qquad \text{in } \Omega.
		\]
		Suppose that $B_d^c(0,R) \subset \Omega$, for some $R>0$. Then there exist positive constants $C= C(N_\gamma,u,R)>0$ $m=\inf_{\partial B_d(0,R)} u$ and $C=\inf_{\partial B_d(0,R)}
		d(z)^{2-N_\gamma}$ such that
		\[
		u(z)\ge C m d(z)^{2-N_\gamma} \qquad \text{in } B_d^c(0,R).
		\]
	\end{lem}
	\begin{proof}
		Define $M_1 = R^{N_\gamma-2} \int_{B_d(0,2R)} u(z) >0$ and $v(z) = M_1 d(z)^{2-N_\gamma}$. Then $v$ is a fundamental solution of $-\Delta_\gamma v=0$, so by applying Lemma \ref{lem3.4} in the domain $B_d^c(0,2R)$, we are done.
	\end{proof}
	We now apply the preceding estimates to the critical
	Grushin-Choquard equation \eqref{1.1}. 
	
	\begin{proof}[Proof of Theorem \ref{thm1.2}]
	Let $u$ be any nonnegative weak solution $u\in\D$ of the critical Grushin-Choquard equation \eqref{1.1}. Set
	\[
	V(z):= \left( \int_{\mathbb R^N}
	\frac{|u(w)|^{\2}}{d(z-w)^\mu}\dw \right) |u(z)|^{\2-2}.
	\]
	Thus, the critical Grushin-Choquard equation falls within the framework of \eqref{3.1}. By the Proposition \ref{Hardy} and the Grushin Sobolev embedding, $V\in L^{N_\gamma/2}(\mathbb R^N).$ From the Lemma \ref{lem3.1}, we know that
	$u\in L_{\mathrm{loc}}^r(\mathbb{R}^N)$ for every $0<r<\infty,$
	and the decay estimate \eqref{3.6} holds for sufficiently large $\overline{r}\ge \widehat r$ and $R>R_0>1$. Then, by the Proposition \ref{Hardy} together with the decay estimate \eqref{3.6}, for any sufficiently large $q>\frac{N_\gamma}{2},$
	there exists $\overline{r}\ge \widehat r\ge 2^*_\gamma$ such that, for every $R>R_0$,
	\begin{align}
		\|V\|_{L^q(B_d(0,R))}
		&\le C\|u\|_{L^{\overline{r}}(\mathbb{R}^N)}^{2 \2-2} \le C\left(
		\|u\|_{L^{\overline{r}}(B_d(0,2R))}^{2\2-2} +
		\|u\|_{L^{\overline{r}}( B_d^c(0,2R))}^{2\2-2}
		\right) \notag\\
		&\le C\left\{\|u\|_{L^{\overline{r}}(B_d(0,2R))}^{2\2-2} +\left( CR^{-\frac{N_\gamma-2}{2}- \frac{\sigma}{2}}\right)^{2\2-2}
		\right\} <\infty. \nonumber
	\end{align}
	Hence, $V\in L_{\mathrm{loc}}^q(\mathbb{R}^N)$ for some $q>\frac{N_\gamma}{2}.$
	
	Assume now that the decay estimate \eqref{3.6} holds for sufficiently large $\overline{r}\ge \widehat r$ and $R>R_0>1.$
	Applying the Proposition \ref{Hardy} and H\"older's inequality, for any sufficiently large $q>\frac{N_\gamma}{2},$
	and setting $\widetilde R=4R_0,$ we obtain
	\begin{align}
		\|V\|_{L^q(B_d(z,1))}
		&\le \left\|\left( \int_{\R^N} \frac{|u(w)|^{\2}\chi_{B_d^c(0,4R_0)}(w)}{d(z-w)^\mu} \dw
		\right)|u|^{\2-2}\right\|_{L^q(B_d(z,1))} \nonumber\\
		& \quad + \left\| \left( \int_{\R^N} \frac{|u(w)|^{\2}\chi_{B_d(0,4R_0)}(w)}{d(z-w)^\mu} \dw
		\right)|u|^{\2-2}\right\|_{L^q(B_d(z,1))} \nonumber \\
		&\le C\|u\|_{L^{\overline{r}}(B_d^c(0,4R_0))}^{2\2-2}  +
		|B_d(0,1)|^{\frac{\2}{\overline{r}}-\frac{N_\gamma-\mu}{N_\gamma}} R_0^{-\mu} \|u\|_{L^{\2}(B_d(0,4R_0))}^{\2}
		\|u\|_{L^{\overline{r}}(B_d^c(0,4R_0))}^{\2-2} \nonumber \\
		&\le C\left\{ \left(
		\frac{C}{(2R_0)^{\frac{N_\gamma-2}{2}+\frac{\sigma}{2}}}
		\right)^{2\2-2} + R_0^{-\mu} \left(
		\frac{C}{(2R_0)^{\frac{N_\gamma-2}{2}+\frac{\sigma}{2}}}
		\right)^{\2-2}\|u\|_{L^{\2}(\mathbb{R}^N)}^{\2}
		\right\} \nonumber \\
		&\le C R_0^{-2} \le C,
		\qquad \forall d(z)>2\widetilde R, \nonumber
	\end{align}
	where the constant $C>0$ is independent of $z$ and $\widetilde R$. Therefore, the uniform boundedness condition \eqref{3.7} is satisfied.
	
	Finally, suppose that $u(z)\le Cd(z)^{-\alpha}$
	for some $C>0$ and $\alpha> \frac{N_\gamma-2}{2}$,
	whenever $d(z)$ is sufficiently large. In fact, Lemma \ref{lem3.2} already guarantees this property since
	$u(z)\le C\left(1+d(z)^{\frac{N_\gamma-2}{2}+\frac{\sigma}{2}} \right)^{-1}$ for some $\sigma>0$. Therefore, one can get
	\begin{equation}\label{3.20}
		\int_{\mathbb R^N}
		\frac{|u(w)|^{\2}}{d(z-w)^\mu}\dw
		\le C d(z)^{N_\gamma-\mu-\2 \alpha}, \qquad \text{ for } d(z) \geq 2R,
	\end{equation}
	see Appendix \ref{app2}, for the verification. Hence, for $d(z) >R$ large enough.
	\begin{align*}
		V(z) = \left(\int_{\R^N} \frac{|u(w)|^{\2}}{d(z-w)^\mu}\dw \right) |u(z)|^{\2-2}
		\le Cd(z)^{N_\gamma-\mu-\2 \alpha} d(z)^{-(\2-2)\alpha}
		= Cd(z)^{-\beta},
	\end{align*}
	where $\beta = \2 \alpha +\mu-N_\gamma+(\2-2)\alpha =
	2+(\2-1)\sigma\big) >2.$
	Thus, all the assumptions on $V$ of Lemma \ref{lem3.5} are fulfilled. Then applying this lemma on the domain $B_d^c(0,R)$ together with Lemma \ref{lem3.1}, we get a constant $C_0>0$ such that
	\[   u(z) \le \frac{C_0}{1+d(z)^{N_\gamma-2}} \qquad \text{ in } \R^N.  \]
	From \cite[Theorem 4.1]{Fazio}, $u$ must be positive as proved in \cite{Gandal}. Finally, we apply Lemma \ref{lem3.6} on the domain $B_d^c(0,R)$ and combining this with Lemma \ref{lem3.1}, we conclude that there exists a constant $c_0>0$ satisfying
	\[   u(z) \ge \frac{c_0}{1+d(z)^{N_\gamma-2}} \qquad \text{ in } \R^N. \]
	This completes the proof of Theorem \ref{thm1.2}.
	\end{proof}
	
	\section{Nonlocal Br\'ezis-Nirenberg problem}
	\label{sec4} 
	Let $\Omega \subset \R^N$ be a bounded domain. By Proposition \ref{Hardy} and the Sobolev inequality, there exists a constant $C_{N_\gamma, \mu} >0$ such that
	\begin{align}
	\int_{\Omega} \int_{\Omega} \frac{|u(z)|^{\2} |u(w)|^{\2}}{d(z-w)^\mu} \dz \dw 
	\leq C_{N_\gamma, \mu} \|u\|_{L^{2^*_\gamma}(\Omega)}^{2\2} 
	\leq C \|\nabla_\gamma u\|_{L^{2}(\Omega)}^{2\2} \nonumber,
	\end{align}
	for every $u\in H^1_{0,\gamma}(\Omega)$.
	We denote $S_{H,L,\gamma}(\Omega)$ as the best constant associated with the above inequality, that is
	\begin{equation}\nonumber
	S_{H,L,\gamma}(\Omega) : = \inf \left\{ \|\nabla_\gamma u\|^2_{L^2(\Omega)} \ :\  u \in H^{1}_{0,\gamma}(\Omega), \ \int_{\Omega} \int_{\Omega} \frac{ |u(z)|^{\2} |u(w)|^{\2}}{d(z-w)^\mu} \dz \dw =1 \right\}.  
	\end{equation}
	We first show that the best constant on $\Omega$ coincides with the corresponding constant on $\mathbb{R}^N$.
	\begin{lem}\label{lem4.1}
	Assume that $\Omega \subset \R^N$ is open with $\Omega \cap \{ x=0\} \neq \emptyset$. Then $S_{H,L,\gamma}(\Omega) = S_{H,L,\gamma}$.
	\end{lem}
	\begin{proof}
	It is easy to see that $S_{H,L,\gamma} \le S_{H,L,\gamma}(\Omega)$, by definition. Let $\{u_i\}$ be a minimizing sequence for $S_{H,L,\gamma}$ in $C_0^\infty(\R^N)$, i.e. 
	$$\int_{\R^N} \int_{\R^N} \frac{ |u_i(z)|^{\2} |u_i(w)|^{\2}}{d(z-w)^\mu} \dz \dw =1 \quad \text{ and } \quad \|\nabla_\gamma u_i\|^2_{L^2(\R^N)} \to S_{H,L,\gamma}.$$
	Since $\Omega\cap\{x=0\}\neq\emptyset$ and the Grushin operator is invariant under translations in the $y$-variables, we may assume, after a translation in the $y$-variables, that $0\in\Omega$. Choosing $(0,y_i) \in \R^m \times\R^n$ and $\sigma_i>0$ such that the rescaled sequence $u_i^{\sigma_i, y_i}(z) = \sigma_i^{\frac{N_\gamma-2}{2}} u_i(\sigma_i x, \sigma_i^{\gamma+1} y+ y_i) \in C_0^\infty(\Omega)$ satisfies
	\[  \int_{\Omega} \int_{\Omega} \frac{ |u_i^{\sigma_i,y_i}(z)|^{\2} |u_i^{\sigma_i,y_i}(w)|^{\2}}{d(z-w)^\mu} \dz \dw = \int_{\R^N} \int_{\R^N} \frac{ |u_i(z)|^{\2} |u_i(w)|^{\2}}{d(z-w)^\mu} \dz \dw \]  and  $\|\nabla_\gamma u_i^{\sigma_i, y_i}\|^2_{L^2(\Omega)} = \|\nabla_\gamma u_i\|^2_{L^2(\R^N)}.$ 
	Therefore, $S_{H,L,\gamma}(\Omega) \le S_{H,L,\gamma}$.
	\end{proof}
	To study the problem \eqref{1} by the variational method, we introduce the associated energy functional $J_\gamma: H^1_{0,\gamma}(\Omega) \to \R$ by
	\[  J_\gamma(u) = \frac{1}{2} \int_\Omega |\nabla_\gamma u|^2 \dz - \frac{\lambda}{2} \int_\Omega u^2 \dz - \frac{ 1}{2\2} \int_\Omega \int_\Omega \frac{|u(z)|^{\2} |u(w)|^{\2}}{d(z-w)^\mu} \dz \dw.\]
	Then by Proposition \ref{Hardy}, we have $J_\gamma \in C^1(H^1_{0,\gamma}(\Omega), \R)$. Moreover, $u$ is a weak solution of \eqref{1} if and only if $u$ is a critical point of the functional $J_\gamma$.
	
	Next, we state the following two results, which are important for proving the compactness of Palais-Smale sequences. For their proofs, we refer to \cite[Lemmas 6 and 7]{Kanungo} and Lemma \ref{lem4.1}.
	\begin{lem}
	\label{lem4.2}
	Let $ N \geq 3$, $ 0 < \mu < N_\gamma $, and $\lambda > 0$. If $\{u_i\}\subset H^1_{0,\gamma}(\Omega)$ is a Palais-Smale sequence of $J_\gamma$, then $\{u_i\}$ is bounded in  $H^1_{0,\gamma}(\Omega)$. Moreover, if $u \in H^1_{0,\gamma}(\Omega)$ is the weak limit of $\{u_i\}$, then $u$ is a weak solution of the problem \eqref{1}.
	\end{lem}
	
	\begin{lem}
	\label{lem4.3}
	Let $ N \geq 3$, $ 0 < \mu < N_\gamma $, and $\lambda > 0$. If $\{u_i\}$ is a Palais-Smale sequence of $J_\gamma$ at level $c$ with
	\[
	c < \frac{N_\gamma + 2 - \mu}{4N_\gamma - 2\mu } S^{\frac{2N_\gamma - \mu}{N_\gamma + 2 - \mu}}_{H,L,\gamma},
	\]
	then the functional $J_\gamma$ satisfies the Palais-Smale condition at level $c$.
	\end{lem}
	We next establish the mountain-pass geometry of the functional $J_\gamma$.
	\begin{lem}\label{lem4.6}
	Assume that $N \ge 3$ and $\lambda\in(0,\lambda_1)$. Then the functional $J_\gamma$ satisfies the following properties:
	\begin{enumerate}
		\item There exist $\kappa,\rho>0$ such that $J_\gamma(u)\geq \kappa$ for all $u\in H^1_{0,\gamma}(\Omega)$ with $\|\nabla_\gamma u\|_{L^2(\Omega)}=\rho.$
		\item There exists $e\in H^1_{0,\gamma}(\Omega)$ with
		$\|\nabla_\gamma e\|_{L^2(\Omega)}>\rho$ such that
		$J_\gamma(e)<0$.
	\end{enumerate}
	\end{lem}
	\begin{proof}
	By the definition of $\lambda_1$, the Grushin Sobolev inequality, and Proposition \ref{Hardy}, we have
	\begin{align*}
		J_\gamma(u) 
		& \geq \frac12\left(1-\frac{\lambda}{\lambda_1}\right)
		\|\nabla_\gamma u\|_{L^2(\Omega)}^2
		-C\|u\|_{L^{2^*_\gamma}(\Omega)}^{2\2}\\
		&\geq \frac12\left(1-\frac{\lambda}{\lambda_1}\right)
		\|\nabla_\gamma u\|_{L^2(\Omega)}^2
		-C\|\nabla_\gamma u\|_{L^2(\Omega)}^{2\2}.
	\end{align*}
	Since $2\2>2$, for $\rho>0$ sufficiently small, there exists $\kappa >0$ such that $J_\gamma(u)\geq \kappa$ whenever
	$\|\nabla_\gamma u\|_{L^2(\Omega)}=\rho$. This proves (i).
	
	For (ii), take any $u\in H^1_{0,\gamma}(\Omega)\setminus \{0\}$. Then
	\begin{align*}
		J_\gamma(tu) = \frac{t^2}{2} \left( \int_\Omega|\nabla_\gamma u|^2\dz -\lambda\int_\Omega u^2\dz \right) -\frac{t^{2\2}}{2\2} \int_\Omega\int_\Omega
		\frac{|u(z)|^{\2}|u(w)|^{\2}}{d(z-w)^\mu}\dz\dw.
	\end{align*}
	Since $2\2>2$ and the nonlocal term is positive, $J_\gamma(tu)\longrightarrow-\infty$ as $t\to\infty$.
	Therefore, for $t>0$ sufficiently large, $e:=tu$ satisfies
	$\|\nabla_\gamma e\|_{L^2(\Omega)}>\rho$ and $J_\gamma(e)<0$.
	\end{proof}
 Let $U>0$ be an extremal for \eqref{hls}. Then, up to a normalization, $U$ solves \eqref{1.1} and satisfies
	\begin{equation}\nonumber
	\int_{\R^N} |\nabla_\gamma U|^2 \dz = \int_{\R^N} \int_{\R^N} \frac{|U(z)|^{\2} |U(w)|^{\2}}{d(z-w)^\mu}\dz \dw = S_{H,L,\gamma}^{\frac{2N_\gamma-\mu}{N_\gamma+2-\mu}}.
	\end{equation}
	For any $\varepsilon>0$, the rescaled functions
	\[
	U_\varepsilon(z) :=\varepsilon^{-\frac{N_\gamma-2}{2}}
	U\bigl(\delta_{\varepsilon^{-1}}z\bigr), 
	\]
	satisfy \eqref{1.1} and 
	\begin{equation}\label{4.1}
	\int_{\R^N} |\nabla_\gamma U_\varepsilon|^2 \dz = \int_{\R^N} \int_{\R^N} \frac{|U_\varepsilon(z)|^{\2} |U_\varepsilon(w)|^{\2}}{d(z-w)^\mu}\dz \dw = S_{H,L,\gamma}^{\frac{2N_\gamma-\mu}{N_\gamma+2-\mu}}.
	\end{equation}
	Since $\Omega \cap \{ x=0\} \neq \emptyset$, we can assume, without loss of generality, that $0\in \Omega$, since the Grushin operator is invariant under the translations in the $y$ variable.
	Choose $\tau>0$ such that $B_d(0,\tau)\subset\Omega$, and let
	$\psi\in C_0^\infty(B_d(0,\tau))$ such that $0\leq\psi\leq1$ and $\psi \equiv 1$ in $B_d(0,\tau/2).$ Define $$u_\varepsilon:=\psi U_\varepsilon.$$ 
	
	We recall the polar coordinates formula for $d$-radial functions. For every $0\leq \tau_1< \tau_2$ and every measurable function $f:[\tau_1,\tau_2]\to\mathbb R$, we have
	$$
	\int_{B_d(0,\tau_2)\setminus B_d(0,\tau_1)} f(d(z))\ \dz =
	N_\gamma |B_d(0,1)| \int_{\tau_1}^{\tau_2}f(r)r^{N_\gamma-1}\ \mathrm{d}r,
	$$
	provided at least one of the two integrals exists.

	\begin{lem}\label{lem4.4}
	The following estimates hold as $\varepsilon \to 0$
	\begin{align}
		& \int_\Omega |\nabla_\gamma u_\varepsilon|^2 \dz \le    S_{H,L,\gamma}^{\frac{2N_\gamma-\mu}{N_\gamma+2-\mu}} +  O(\varepsilon^{N_\gamma-2}) \label{4.2} \\
		& \int_{\Omega}\int_{\Omega}
		\frac{|u_\varepsilon(z)|^{\2}|u_\varepsilon(w)|^{\2}}
		{d(z-w)^\mu}\dz\dw \geq S_{H,L,\gamma}^{\frac{2N_\gamma-\mu}{N_\gamma+2-\mu}}
		-O\left(\varepsilon^{\frac{2N_\gamma-\mu}{2}}\right) \label{4.3} \\
		& \int_\Omega |u_\varepsilon|^{2}\dz \geq 
		\left\{\begin{aligned}
			C\varepsilon^2 + O(\varepsilon^{N_\gamma-2}) && \text{ if } N_\gamma>4,\\
			C \varepsilon^2 |\ln \varepsilon| + O(\varepsilon^2) && \text{ if } N_\gamma =4,\\
			C \varepsilon^{N_\gamma-2} + O(\varepsilon^{2}) && \text{ if } N_\gamma<4,
		\end{aligned}
		\right. \label{4.4}
	\end{align}
	where $C>0$ is independent of $\varepsilon$.
	\end{lem}
	\begin{proof}
	From Theorem \ref{thm1.2}, $U$ satisfies
	\begin{equation}\label{4.5}
		c_1d(z)^{2-N_\gamma} \leq U(z)\leq c_2d(z)^{2-N_\gamma}
		\qquad\text{for }d(z)\geq R_0,
	\end{equation}
	for some constants $c_1, c_2>0$ and some large $R_0>0$.
	We observe that
	\begin{align}
		\int_\Omega |\nabla_\gamma u_\varepsilon|^2 \dz 
		&= \int_\Omega \psi^2 |\nabla_\gamma U_\varepsilon|^2 \dz + 2 \int_\Omega \psi U_\varepsilon \nabla_\gamma \psi \cdot \nabla_\gamma U_\varepsilon \dz + \int_\Omega  |\nabla_\gamma \psi|^2 U_\varepsilon^2 \dz \nonumber \\
		& = \int_\Omega \nabla_\gamma U_\varepsilon \cdot \nabla_\gamma(\psi^2 U_\varepsilon) \dz + \int_\Omega  |\nabla_\gamma \psi|^2 U_\varepsilon^2 \dz \nonumber \\
		& = \int_{\Omega}\int_{\R^N} \frac{|U_\varepsilon(z)|^{\2}|U_\varepsilon(w)|^{\2} \psi(z)^2}{d(z-w)^\mu}\dz\dw + \int_\Omega  |\nabla_\gamma \psi|^2 U_\varepsilon^2 \dz \nonumber \\
		& \le \int_{\R^N}\int_{\R^N} \frac{|U_\varepsilon(z)|^{\2}|U_\varepsilon(w)|^{\2}}{d(z-w)^\mu}\dz\dw + \int_\Omega  |\nabla_\gamma \psi|^2 U_\varepsilon^2 \dz, \nonumber
	\end{align}
	where we have used $0 \le \psi \le 1$. From \eqref{4.1}, we have 
	\begin{equation}\label{4.6}
		\int_\Omega |\nabla_\gamma u_\varepsilon|^2 \dz \le S_{H,L,\gamma}^{\frac{2N_\gamma-\mu}{N_\gamma+2-\mu}} + \int_\Omega  |\nabla_\gamma \psi|^2 U_\varepsilon^2 \dz.
	\end{equation}
	Using the fact that $\psi \equiv 1$ in $B_d(0,\tau/2)$ and $\psi \equiv 0$ in $B_d^c(0,\tau)$, we get
	\begin{align*}
		\int_\Omega  |\nabla_\gamma \psi|^2 U_\varepsilon^2 \dz 
		& \le C \varepsilon^{2-N_\gamma} \int_{B_d(0,\tau) \setminus B_d(0,\tau/2)} U(\delta_{\varepsilon^{-1}}z)^2 \dz \le C \varepsilon^2 \int_{B_d(0,\tau/\varepsilon) \setminus B_d(0,\tau/2\varepsilon)} U(z)^2 \dz.
	\end{align*}
	By \eqref{4.5}, we have
	\begin{align*}
		\int_\Omega  |\nabla_\gamma \psi|^2 U_\varepsilon^2 \dz 
		\le C \varepsilon^2 \int_{B_d(0,\tau/\varepsilon) \setminus B_d(0,\tau/2\varepsilon)} \frac{\dz}{d(z)^{2N_\gamma-4}} = C \varepsilon^2 \int_{\tau/2\varepsilon}^{\tau/\varepsilon} \frac{\text{d}r}{r^{N_\gamma-3}} = O(\varepsilon^{N_\gamma-2}).
	\end{align*}
	Combining this with \eqref{4.6}, we obtain \eqref{4.2}.
	On the other hand, 
	\begin{align}
		&\int_{\Omega}\int_{\Omega}\frac{|u_\varepsilon(z)|^{2_{\gamma,\mu}^*} |u_\varepsilon(w)|^{2_{\gamma,\mu}^*}}
		{d(z-w)^\mu}\dz\dw \nonumber\\
		&\geq \int_{B_d(0,\tau/2)} \int_{B_d(0,\tau/2)}
		\frac{|U_\varepsilon(z)|^{\2}|U_\varepsilon(w)|^{\2}}
		{d(z-w)^\mu}\dz\dw \nonumber\\
		&= \int_{\R^N} \int_{\R^N}
		\frac{|U_\varepsilon(z)|^{\2}|U_\varepsilon(w)|^{\2}}
		{d(z-w)^\mu}\dz\dw- 2\int_{B_d^c(0,\tau/2)} \int_{B_d(0,\tau/2)}
		\frac{|U_\varepsilon(z)|^{\2}|U_\varepsilon(w)|^{\2}}
		{d(z-w)^\mu}\dz\dw \nonumber\\
		& \qquad - \int_{B_d^c(0,\tau/2)} \int_{B_d^c(0,\tau/2)}
		\frac{|U_\varepsilon(z)|^{\2}|U_\varepsilon(w)|^{\2}}
		{d(z-w)^\mu}\dz\dw \nonumber\\
		&:= S_{H,L,\gamma}^{\frac{2N_\gamma-\mu}{N_\gamma+2-\mu}}
		-2A- B.
		\label{4.7}
	\end{align}
	Using Proposition \ref{Hardy} and the decay estimate
	\eqref{4.5}, we obtain
	\begin{align*}
		A & = \int_{B_d^c(0,\tau/2)} \int_{B_d(0,\tau/2)}
		\frac{|U_\varepsilon(z)|^{\2}|U_\varepsilon(w)|^{\2}}
		{d(z-w)^\mu}\dz\dw \\
		& = \int_{B_d^c(0,\tau/2\varepsilon)} \int_{B_d(0,\tau/2\varepsilon)} \frac{|U(z)|^{\2} |U(w)|^{\2}}{d(z-w)^\mu}\dz\dw \\
		& \le C \left( \int_{B_d^c(0,\tau/2\varepsilon)} |U(z)|^{2^*_\gamma} \dz \right)^{\frac{2N_\gamma-\mu}{2N_\gamma}} \left( \int_{B_d(0,\tau/2\varepsilon)} |U(w)|^{2^*_\gamma} \dw \right)^{\frac{2N_\gamma-\mu}{2N_\gamma}} \\
		& \le C \left( \int_{B_d^c(0,\tau/2\varepsilon)} \frac{\dz}{d(z)^{2N_\gamma}}\right)^{\frac{2N_\gamma-\mu}{2N_\gamma}} \left( \int_{\R^N} |U(w)|^{2^*_\gamma} \dw \right)^{\frac{2N_\gamma-\mu}{2N_\gamma}} \\
		& \le C \left( \int_{\tau/2\varepsilon}^\infty \frac{ \text{d}r}{r^{N_\gamma+1}} \right)^{\frac{2N_\gamma-\mu}{2N_\gamma}} = O(\varepsilon^{\frac{2N_\gamma-\mu}{2}}).
	\end{align*}
	Again applying Proposition \ref{Hardy} and the decay estimate
	\eqref{4.5}, we have
	\begin{align*}
		B = \int_{B_d^c(0,\tau/2\varepsilon)} \int_{B_d^c(0,\tau/2\varepsilon)} \frac{|U(z)|^{\2} |U(w)|^{\2}}{d(z-w)^\mu}\dz\dw  \le C \left( \int_{B_d^c(0,\tau/2\varepsilon)} |U(z)|^{2^*_\gamma} \dz \right)^{\frac{2N_\gamma-\mu}{N_\gamma}} = O(\varepsilon^{2N_\gamma-\mu}).
	\end{align*}
	Thus, by \eqref{4.7}, we obtain \eqref{4.3}. The estimate \eqref{4.4} follows by the same argument as in  \cite[Proposition 4.2]{Alves}. This completes the proof.
	\end{proof}

	\begin{proof}[Proof of Theorem \ref{thm1.3}]
	We first assume that $N_\gamma \ge 4$ and $\lambda \in (0,\lambda_1)$. By Lemma \ref{lem4.6}, $J_\gamma$ has the mountain-pass geometry. Hence, by the mountain-pass theorem without the Palais-Smale condition (see \cite{Willem}),
	there exists a Palais-Smale sequence $\{u_i\}$ at the minimax level 
	\[   c = \inf_{\eta \in \Gamma} \max_{t\in [0,1]} J_\gamma(\eta(t)) >0,\]
	where $\Gamma:= \{ \eta \in C([0,1], H^1_{0,\gamma}(\Omega)) : \eta(0)=0, J_\gamma(\eta(1)) <0 \}.$
	For $u\in H^1_{0,\gamma}(\Omega) \setminus \{0\}$, define 
	\[  \mathcal{Q}_\lambda(u) := \frac{\int_\Omega |\nabla_\gamma u|^2\dz
		-\lambda\int_\Omega |u|^2\dz}{
		\left(\int_\Omega\int_\Omega
		\frac{|u(z)|^{\2}|u(w)|^{\2}}{d(z-w)^\mu}\dz\dw
		\right)^{\frac{N_\gamma-2}{2N_\gamma-\mu}}}. \]
	If $N_\gamma=4$, Lemma \ref{lem4.4} gives
	\begin{align*}
		\mathcal{Q}_\lambda(u_\varepsilon)
		& \le \frac{S_{H,L,\gamma}^{\frac{8-\mu}{6-\mu}} - \lambda C \varepsilon^2 |\ln \varepsilon| + O(\varepsilon^{2})}{\left( S_{H,L,\gamma}^{\frac{8-\mu}{6-\mu}} - O(\varepsilon^{\frac{8-\mu}{2}}) \right)^{\frac{2}{8-\mu}}}\\
		& \le S_{H,L,\gamma} -  \lambda C \varepsilon^2 |\ln \varepsilon| + O(\varepsilon^{2}) < S_{H,L,\gamma},
	\end{align*}
	for $\varepsilon>0$ sufficiently small. For $N_\gamma>4$, using Lemma \ref{lem4.4} in the similar way, we also obtain
	\begin{equation*}
		\mathcal{Q}_\lambda(u_\varepsilon) < S_{H,L,\gamma},
	\end{equation*}
	for $\varepsilon>0$ sufficiently small. Therefore, 
	\begin{align}
		0<\max_{t\ge 0}J_\gamma(tu_\varepsilon)
		&= \max_{t\ge 0}\left\{\frac{t^2}{2}\int_\Omega |\nabla_\gamma u_\varepsilon|^2\dz -\frac{\lambda t^2}{2}
		\int_\Omega u_\varepsilon^2\dz -\frac{t^{2\2 }}{2\2}
		\int_\Omega\int_\Omega
		\frac{|u_\varepsilon(z)|^{\2}|u_\varepsilon(w)|^{\2}}{d(z-w)^\mu}\dz\dw \right\} \nonumber\\
		&= \frac{N_\gamma+2-\mu}{4N_\gamma-2\mu} \mathcal{Q}_\lambda(u_\varepsilon)^{\frac{2N_\gamma-\mu}{N_\gamma+2-\mu}} \nonumber\\
		&<\frac{N_\gamma+2-\mu}{4N_\gamma-2\mu}
		S_{H,L,\gamma}^{\frac{2N_\gamma-\mu}{N_\gamma+2-\mu}}. \nonumber
	\end{align}
	Since $J_\gamma(tu_\varepsilon)\to-\infty$ as $t\to\infty$, after choosing $t>0$ sufficiently large, the path
	$t\mapsto tu_\varepsilon$ belongs to $\Gamma$. Hence
	\[
	0<c \leq\max_{t\ge 0}J_\gamma(tu_\varepsilon)
	<
	\frac{N_\gamma+2-\mu}{4N_\gamma-2\mu}
	S_{H,L,\gamma}^{\frac{2N_\gamma-\mu}{N_\gamma+2-\mu}}.
	\]
	By Lemma \ref{lem4.3}, $J_\gamma$ satisfies the
	Palais-Smale condition at level $c$. Thus, the
	Palais-Smale sequence $u_i$ has a subsequence converging strongly in $H^1_{0,\gamma}(\Omega)$ to some $u$. By Lemma \ref{lem4.2}, the limit $u$ is a weak solution of \eqref{1}. Since $c>0$, we have $u\not \equiv 0$. Hence, $u$ is a nontrivial weak solution of \eqref{1}.
	
	Now suppose that $N_\gamma <4$. Let $e_1$ be an eigenfunction corresponding to $\lambda_1$. Then, $\mathcal{Q}_{\lambda_1}(e_1) =0$. Since $\lambda \mapsto \mathcal{Q}_\lambda(e_1)$ is continuous, there exists $0< \overline{\lambda} < \lambda_1$ such that
	\[    \mathcal{Q}_{\lambda}(e_1) < S_{H,L,\gamma} \quad \text{ for every } \lambda \in (\overline{\lambda}, \lambda_1).\]
	Therefore, for every $\lambda \in (\overline{\lambda}, \lambda_1)$, the preceding argument applies and yields a nontrivial weak solution. 
	\end{proof}
	
	\section{Appendix}
	\subsection{Proof of the equation (\ref{3.19})}
	\label{app1} 
	We set $F(z)=\frac{|x|^2}{d(z)^2},$
	$\tilde{v}(z)=e^{\frac{\varepsilon}{6}F(z)}
	d(z)^{2-N_\gamma-\varepsilon}.$ Here, we compute $\Delta_\gamma \tilde{v}$, which is used in the proof of Lemma \ref{lem3.3}.
	For $z = (x,y) \in \R^m \times \R^n$, $z\neq 0$ and $\theta < 0$, we first compute $\nabla_\gamma d(z)^{\theta}$ and $\Delta_\gamma d(z)^{\theta}$. Let $A(z) := |x|^{2(\gamma+1)} + (\gamma+1)^2 |y|^2$ and $\tilde{\theta} : = \theta/2(\gamma+1)$, then $d^{\theta} = A^{\tilde \theta}$. By a direct computations, one obtain $ \nabla_x d^{\theta} = 2(\gamma+1) \tilde{\theta} A^{\tilde{\theta}-1} |x|^{2\gamma} x$ and $\nabla_y d^{\theta} = 2(\gamma+1)^2\tilde{\theta} A^{\tilde{\theta}-1} y$. Then 
	\begin{align*} 
	\nabla_\gamma d^{\theta}  &= \Big(\nabla_x d^{\theta}  , |x|^{\gamma} \nabla_y d^{\theta} \Big) = 2(\gamma+1)\tilde{\theta} A^{\tilde{\theta}-1}|x|^\gamma \Big( |x|^\gamma x, (\gamma+1)y \Big) \\
	\Delta_x d^{\theta} &= \text{div}_x \nabla_x d^{\theta} = 2(\gamma+1) \tilde{\theta} A^{\tilde{\theta}-2} |x|^{2\gamma} \left[ 2(\gamma+1) (\tilde{\theta} -1) |x|^{2(\gamma+1)} + (2\gamma +m)A \right], \\
	\Delta_y d^{\theta} &= \text{div}_y \nabla_y d^{\theta} = 2(\gamma+1)^2 \tilde{\theta} A^{\tilde{\theta}-2} \left[ 2(\gamma+1)^2 (\tilde{\theta}-1)|y|^2 + n A \right].
	\end{align*}
	We further obtain that
	\begin{align*}
	\Delta_\gamma d^{\theta} & = \Delta_x d^{\theta} + |x|^{2\gamma}\Delta_y d^{\theta}\\
	& = 2(\gamma+1) \tilde{\theta} A^{\tilde{\theta}-2} |x|^{2\gamma} \Big[ 2(\gamma+1) (\tilde{\theta} -1) \Big( |x|^{2(\gamma+1)} + (\gamma+1)^2 |y|^2 \Big) + \Big( 2\gamma +m + (\gamma+1)n \Big)A \Big]\\
	& = 2(\gamma+1) \tilde{\theta} A^{\tilde{\theta}-1} |x|^{2\gamma} \Big[ 2(\gamma+1) (\tilde{\theta} -1) +  2\gamma + N_\gamma \Big]
	\end{align*}
	On simplifying, we have
	\begin{equation}\label{A.2}
	\nabla_x d^\theta = \theta d^{\theta - 2(\gamma+1)} |x|^{2\gamma} x,\quad \nabla_y d^\theta= \theta(\gamma+1) d^{\theta - 2(\gamma+1)} y, \quad \nabla_\gamma d^{\theta}  = \theta |x|^{\gamma} d^{\theta - 2(\gamma+1)} \Big( |x|^\gamma x, (\gamma+1) y \Big),
	\end{equation}
	and 
	\begin{equation}\label{A.3}
	\Delta_\gamma d^{\theta}  = \theta (\theta + N_\gamma -2) |x|^{2\gamma} d^{\theta - 2(\gamma+1)},
	\quad \text{ for } z\neq 0, \theta <0.
	\end{equation}
	Next, we compute $\nabla_\gamma F(z)$ and $\Delta_\gamma F(z)$, where $F(z)= |x|^2 d(z)^{-2}$. Using \eqref{A.2} with $\theta = -2$, we get $\nabla_x F(z) = 2d^{-2} x -2 |x|^{2(\gamma+1)}  d^{-2(\gamma+2)} x$, $\nabla_y F(z) = -2 (\gamma+1) |x|^2 d^{-2(\gamma+2)} y$ and 
	$  \nabla_\gamma F = \Big( 2d^{-2} x -2 |x|^{2(\gamma+1)}  d^{-2(\gamma+2)} x, -2 (\gamma+1) |x|^{\gamma+2} d^{-2(\gamma+2)}y \Big)$
	Therefore, 
	\begin{align*}
	|\nabla_\gamma F|^2 &= 4|x|^2 d^{-4} \left| 1- |x|^{2(\gamma+1)} d^{-2(\gamma+1)}\right|^2 + 4 (\gamma+1)^2 |x|^{2(\gamma+2)} |y|^2 d^{-4(\gamma+2)}\\
	& = 4|x|^2 d^{-4(\gamma+2)} \left| d^{2(\gamma+1)}- |x|^{2(\gamma+1)}  \right|^2 + 4 (\gamma+1)^2 |x|^{2(\gamma+2)} |y|^2 d^{-4(\gamma+2)}\\
	& = 4 (\gamma+1)^2 |x|^2|y|^2 d^{-4(\gamma+2)} \Big[(\gamma+1)^2 |y|^2 + |x|^{2(\gamma+1)} \Big]\\
	& = 4 (\gamma+1)^2 |x|^2|y|^2 d^{-2(\gamma+3)}
	\end{align*}
	For any $\theta < 0$, we observe that 
	\begin{align*}
	\nabla_\gamma F \cdot \nabla_\gamma d^\theta &
	= \nabla_x F \cdot \nabla_x d^{\theta} + |x|^{2\gamma} \nabla_y F \cdot \nabla_y d^\theta\\
	&=2\theta |x|^{2\gamma+2} d^{\theta - 2(\gamma+2)} - 2\theta |x|^{4(\gamma+1)} d^{\theta - 2(2\gamma+3)}- 2(\gamma+1)^2\theta |x|^{2(\gamma+1)} |y|^2d^{\theta -2(2\gamma+3)} \\
	& = 2\theta |x|^{2\gamma+2} d^{\theta - 2(\gamma+2)} - 2\theta |x|^{4(\gamma+1)} d^{\theta - 2(2\gamma+3)}- 2\theta |x|^{2(\gamma+1)} d^{\theta -2(\gamma +2)}\\
	& \quad + 2\theta |x|^{4(\gamma+1)} d^{\theta -2(2\gamma+3)}\\
	& =0. 
	\end{align*}
	Now, we compute $\Delta_\gamma F$. Putting $\theta= -2$ in the above identity, we have $\nabla_\gamma F \cdot \nabla_\gamma d^{-2} =0$. Hence
	\begin{align*}
	\Delta_\gamma F &= \Delta_x F + |x|^{2\gamma} \Delta_y F = \text{div}_x \nabla_x F + |x|^{2\gamma} \text{div}_y \nabla_y F\\
	& = \text{div}_x \Big[ 2d^{-2} x + |x|^2 \nabla_x d^{-2} \Big]+ |x|^{2\gamma} \text{div}_y \Big[ |x|^2 \nabla_y d^{-2} \Big]\\
	& = 2 m d^{-2} + 4 x \cdot \nabla_x d^{-2} + |x|^2 \Delta_x d^{-2} + |x|^{2\gamma+2} \Delta_y d^{-2}\\
	& = 2 m d^{-2} + 4 x \cdot \nabla_x d^{-2} + |x|^2 \Delta_\gamma d^{-2}.
	\end{align*}
	Taking $\theta = -2$ in \eqref{A.2} and \eqref{A.3}, we have
	\begin{align*}
	\Delta_\gamma F = 2 m d^{-2} -8 |x|^{2(\gamma+1)} d^{-2(\gamma+2)} - 2(N_\gamma -4) |x|^{2(\gamma+1)} d^{-2(\gamma+2)} = 2m d^{-2} - 2N_\gamma |x|^{2(\gamma+1)} d^{-2(\gamma+2)}.
	\end{align*}
	Finally, we compute
	\begin{align*}
	\Delta_\gamma \tilde{v} &= \Delta_x \tilde{v} + |x|^{2\gamma} \Delta_y \tilde{v} = \text{div}_x \nabla_x \tilde{v} +|x|^{2\gamma} \text{div}_y \nabla_y \tilde{v}\\
	& = \text{div}_x ( e^{\frac{\varepsilon}{6}F} \nabla_x d^{2-N_\gamma-\varepsilon}+ d^{2-N_\gamma-\varepsilon} \nabla_x e^{\frac{\varepsilon}{6}F}) +|x|^{2\gamma} \text{div}_y ( e^{\frac{\varepsilon}{6}F} \nabla_y d^{2-N_\gamma-\varepsilon}+ d^{2-N_\gamma-\varepsilon} \nabla_y e^{\frac{\varepsilon}{6}F})\\
	& = \text{div}_x \Big[e^{\frac{\varepsilon}{6}F} \nabla_x d^{2-N_\gamma-\varepsilon}+ \frac{\varepsilon}{6} e^{\frac{\varepsilon}{6}F} d^{2-N_\gamma-\varepsilon} \nabla_x F\Big] +|x|^{2\gamma} \text{div}_y \Big[ e^{\frac{\varepsilon}{6}F} \nabla_y d^{2-N_\gamma-\varepsilon}+ \frac{\varepsilon}{6} e^{\frac{\varepsilon}{6}F} d^{2-N_\gamma-\varepsilon} \nabla_y F \Big]\\
	& = e^{\frac{\varepsilon}{6}F} \Big[\frac{\varepsilon}{6}  \nabla_x F \cdot \nabla_x d^{2-N_\gamma-\varepsilon} + \Delta_x  d^{2-N_\gamma-\varepsilon} \Big] +|x|^{2\gamma}e^{\frac{\varepsilon}{6}F} \Big[\frac{\varepsilon}{6}  \nabla_y F \cdot \nabla_y d^{2-N_\gamma-\varepsilon} + \Delta_y  d^{2-N_\gamma-\varepsilon} \Big] \\ 
	& \quad + \frac{\varepsilon}{6} e^{\frac{\varepsilon}{6}F} \Big[ \frac{\varepsilon}{6} d^{2-N_\gamma-\varepsilon} |\nabla_x F|^2 + \nabla_x d^{2-N_\gamma-\varepsilon} \cdot \nabla_x F + d^{2-N_\gamma-\varepsilon} \Delta_x F \Big]\\
	& \qquad + \frac{\varepsilon}{6} |x|^{2\gamma} e^{\frac{\varepsilon}{6}F} \Big[ \frac{\varepsilon}{6} d^{2-N_\gamma-\varepsilon} |\nabla_y F|^2 + \nabla_y d^{2-N_\gamma-\varepsilon} \cdot \nabla_y F + d^{2-N_\gamma-\varepsilon} \Delta_y F \Big].
	\end{align*}
	Choosing $\theta = 2-N_\gamma-\varepsilon <0$ in the identity $\nabla_\gamma F \cdot \nabla_\gamma d^{\theta} = 0$, then we have
	\begin{align*}
	\Delta_\gamma \tilde{v} = e^{\frac{\varepsilon}{6}F} \Big[ \Delta_\gamma d^{2-N_\gamma-\varepsilon} + \frac{\varepsilon}{6}d^{2-N_\gamma-\varepsilon} \Big\{ \frac{\varepsilon}{6}|\nabla_\gamma F|^2 + \Delta_\gamma F \Big\} \Big].
	\end{align*}
	Taking $\theta = 2-N_\gamma - \varepsilon$ in \eqref{A.3}, we have $\Delta_\gamma d^{2-N_\gamma-\varepsilon} = -\varepsilon(2-N_\gamma-\varepsilon) |x|^{2\gamma} d^{-(N_\gamma+\varepsilon+2\gamma)}$. Substituting the values of $\Delta_\gamma d^{2-N_\gamma-\varepsilon}, |\nabla_\gamma F|^2$ and $\Delta_\gamma F$ in the above equation, we get
	\begin{align*}
	\Delta_\gamma \tilde{v} = e^{\frac{\varepsilon}{6}F} d^{2-N_\gamma-\varepsilon} \Big[ \frac{\varepsilon(N_\gamma -2 +\varepsilon) |x|^{2\gamma}}{ d^{2(\gamma+1)}} + \frac{\varepsilon^2(\gamma+1)^2 |x|^2 |y|^2 }{9d^{2(\gamma+3)}}  + \frac{m \varepsilon }{3 d^2}  - \frac{N_\gamma \varepsilon |x|^{2(\gamma+1)} }{3 d^{2(\gamma+2)}} \Big].
	\end{align*}
	\subsection{Verification of (\ref{3.20})}
	\label{app2}
	Fix $z\in \mathbb R^N$ such that $d(z)\ge 2R$. We decompose
	$\mathbb R^N=A_1\cup A_2\cup A_3,$
	where $A_1=\{w:d(w)\le d(z)/2\},
	A_2=\{w:d(z)/2\le d(w)\le 2d(z)\},$
	and $A_3=\{w:d(w)\ge 2d(z)\}.$ Set
	\[
	I_j:=\int_{A_j}\frac{|u(w)|^{\2}}{d(z-w)^\mu}\dw,
	\qquad j=1,2,3.
	\]
	We first estimate $I_1$. For $w\in A_1$, the triangle inequality yields $d(z-w)\ge d(z)-d(w)\ge\frac12 d(z),$ and therefore
	\[
	I_1 \le C d(z)^{-\mu} \int_{A_1}u^{\2}(w)\dw
	\le C d(z)^{-\mu} \left( \int_{d(w)\le R}|u(w)|^{\2} \dw+
	\int_{R<d(w)\le d(z)/2} |u(w)|^{\2}\dw\right).
	\]
	Using the assumption $u\in L^\infty(B_d(0,R))$ (from Lemma \ref{lem3.1}) together with
	$u(w)\le C d(w)^{-\alpha}$ for $d(w)\ge R$, it follows that
	\[
	I_1\le C d(z)^{-\mu}\left(1+\int_{R<d(w)\le d(z)/2} d(w)^{-\2\alpha}\dw\right).
	\]
	Using the polar coordinates,
	\[
	\int_{R<d(w)\le d(z)/2} d(w)^{-\2 \alpha}\dw= C\int_R^{d(z)/2}
	\rho^{N_\gamma-1-\2\alpha}\mathrm{d}\rho,
	\]
	we obtain,
	\[
	I_1 \le C d(z)^{N_\gamma-\mu-\2\alpha}.
	\]
	Next, we estimate $I_2$. For $w\in A_2$, we have
	$\frac{d(z)}2\le d(w)\le 2d(z).$
	Since $d(z)\ge 2R$, it follows that $d(w)\ge R$, and therefore the decay assumption implies
	$u(w)^{\2}\le C d(w)^{-\2 \alpha}\le C d(z)^{-\2 \alpha}.$
	Therefore,
	\[
	I_2 \le C d(z)^{-\2 \alpha} \int_{A_2}\frac{\dw}{d(z-w)^\mu}.
	\]
	Moreover, for $w\in A_2$, $d(z-w)\le C d(z),$
	and hence
	\[
	I_2\le C d(z)^{-\2 \alpha} \int_{d(z-w)\le C d(z)}
	d(z-w)^{-\mu}\dw.
	\]
	Using polar coordinates again, we deduce
	\[
	I_2\le C d(z)^{N_\gamma-\mu-\2\alpha}.
	\]
	Finally, we estimate $I_3$. For $w\in A_3$, we have $d(w)\ge 2d(z)$, and thus $d(z-w)\ge C\ d(w).$
	Since $d(w)\ge R$, the decay assumption gives
	\[
	I_3\le C \int_{d(w)\ge 2d(z)} d(w)^{-\2\alpha-\mu}\dw.
	\]
	Applying once more polar coordinates,
	\[
	I_3 \le C\int_{2d(z)}^\infty \rho^{N_\gamma-1-\2 \alpha-\mu}\mathrm{d}\rho\le
	C d(z)^{N_\gamma-\mu-\2 \alpha}.
	\]
	Combining the estimates for $I_1$, $I_2$, and $I_3$, we conclude that \eqref{3.20} holds.

\section*{Acknowledgement} 
Suman Kanungo acknowledges the financial support from Council of Scientific \& Industrial Research (CSIR), Government of India, File No. 09/1237(15789)/2022-EMR-I. 


\end{document}